\documentclass[leqno,a4paper,11pt]{article}

\usepackage{amsmath,amsthm,amssymb}
\usepackage[utf8]{inputenc}
\usepackage[T1]{fontenc}
\usepackage{comment}

\usepackage{amscd}

\usepackage{cancel}
\usepackage[normalem]{ulem}

\usepackage{enumerate}
\usepackage{bbm}
\usepackage{todonotes}
\usepackage{mathrsfs}
\usepackage{mathabx}
\usepackage{hyperref}
\usepackage{nicefrac}
\usepackage{tikz}
\usetikzlibrary{matrix}

\usepackage{url}
\makeatletter
\g@addto@macro{\UrlBreaks}{\UrlOrds}
\makeatother

\usepackage[sort,numbers]{natbib}

\providecommand{\noopsort}[1]{} 

\newtheorem{Th}{Theorem}[section]
\newtheorem{Prop}[Th]{Proposition}

\newtheorem{Thx}{Theorem}

\newtheorem{Propx}[Thx]{Proposition}

\newtheorem{Lemma}[Th]{Lemma}

\newtheorem{Cor}[Th]{Corollary}
\newtheorem{Corx}[Thx]{Corollary}

\theoremstyle{definition}
\newtheorem{Def}{Definition}[section]
\newtheorem{Remark}[Th]{Remark}

\newtheorem{Example}[Th]{Example}

\newcommand{\beq}{\begin{equation}}
\newcommand{\eeq}{\end{equation}}

\def\scalar(#1,#2){(#1\mid#2)}

\newcommand{\raz}{\mathbbm{1}}
\newcommand{\bax}{\overline{x}}
\newcommand{\baX}{\overline{X}}
\newcommand{\bamu}{\overline{\mu}}

\newcommand{\cs}{{\cal S}}
\newcommand{\ca}{{\cal A}}
\newcommand{\cb}{{\cal B}}

\newcommand{\cd}{{\cal D}}
\newcommand{\ce}{{\cal E}}
\newcommand{\cf}{{\cal F}}
\newcommand{\cg}{{\cal G}}

\newcommand{\xbm}{(X,{\cal B},\mu)}

\newcommand{\ycn}{(Y,{\cal C},\nu)}
\newcommand{\zdk}{(Z,{\cal D},\kappa)}
\newcommand{\ot}{\otimes}
\newcommand{\ov}{\overline}
\newcommand{\la}{\lambda}

\newcommand{\bs}{\mathbb{S}}

\newcommand{\Q}{\mathbb{Q}}

\newcommand{\T}{{\mathbb{T}}}
\newcommand{\C}{{\mathbb{C}}}
\newcommand{\Z}{{\mathbb{Z}}}
\newcommand{\N}{{\mathbb{N}}}

\newcommand{\EE}{{\mathbb{E}}}
\newcommand{\PP}{{\mathbb{P}}}

\newcommand{\vep}{\varepsilon}

\newcommand{\mob}{\boldsymbol{\mu}}

\newcommand{\bfu}{\boldsymbol{u}}

\newcommand{\ck}{\mathcal{K}}

\newcommand{\DISP}{\mathbf{DISP}}

\theoremstyle{remark}

\newcommand{\bbN}{\mathbb{N}}

\newcommand{\bbZ}{\mathbb{Z}}

\renewcommand{\d}{\mathrm{d}}

\renewcommand{\a}{\alpha}
\renewcommand{\b}{\beta}

\newcommand{\ol}[1]{\overline{#1}}

\renewcommand{\t}[1]{\widetilde{#1}}

\begin{document}
\title{Universal models for characteristic classes  and orthogonality in dynamics. II (enclosedness)}
\author{J.\ Aaronson, A.\,I.\ Danilenko, J.\ Ku\l aga-Przymus,  M.\ Lema\'{n}czyk \vspace{10pt}\\  with an appendix ``Separable subsets for d-bar metric'' \\by T. Austin}

\maketitle

\begin{abstract}
We study properties of enclosed (and Markov enclosed) probability-preserving automorphisms and their close connections with the $\bar d$-sepa\-rability of families of ergodic components. We prove a transference principle for orthogonality to bounded sequences, passing from uniquely ergodic to topologically enclosed systems. We also establish the logarithmic strong M\"obius-MOMO property for zero entropy topological systems in which the union of the eigenvalue groups over all ergodic invariant measures is countable. This strengthens the logarithmic M\"obius orthogonality theorem of Huang, Tan and Xu and yields uniform M\"obius orthogonality for ordinary Ces\`aro averages along a set of full logarithmic density common to all continuous observables.
\end{abstract}

\tableofcontents


\section*{Introduction}
Throughout, all probability spaces are standard, and all automorphisms are invertible and probability-preserving. By a topological dynamical system we mean a pair $(X,T)$, where $X$ is a compact metric space and $T\colon X\to X$ is a homeomorphism. The present paper continues the investigations in \cite{Aa-Da-Ku-Le1}, whose notation and basic facts we use (see also \cite{Aa-Da-Ku-Le}).
Similarly to \cite{Aa-Da-Ku-Le1}, a motivation to study  such automorphisms comes from number theory and some details will be discussed toward the end of this Introduction.

We study the existence of common extensions for the ergodic components of possibly non-ergodic probability-preserving automorphisms. An automorphism $T$ is called {\em enclosed}~\footnote{In \cite{Aa-Da-Ku-Le}, they are also called {\em uniformly relatively ergodic} (URE).} if it is a measure-theoretic factor of $\operatorname{Id}_Y\times S$, where $\operatorname{Id}_Y$ is the identity on a probability space $(Y,\eta)$ and $S$ is an ergodic probability-preserving automorphism.

Theorems \ref{theorem:f}, \ref{t:TAustin}, \ref{t:Ture} and Proposition~\ref{t:inv} characterize enclosedness and establish its basic permanence properties. We then develop its Markov operator analogue, characterized in Proposition~\ref{p:jjm}. The final theme is orthogonality to bounded sequences: Theorem \ref{corollary:g} gives a transfer principle based on enclosedness, while Theorem \ref{t:hutaxu1} and Corollary \ref{c:Sdensity} concern the Möbius function.

Our first result (Theorem~\ref{theorem:f} below) shows that enclosedness is equivalent to the existence of a common extension of almost all ergodic components of $T$.

\begin{Thx}
\label{theorem:f}
Let $(X,\nu,T)$ be an automorphism and let $\nu=\int_{\Gamma}\nu_\gamma\,d\PP(\gamma)$ denote its ergodic decomposition.
The following are equivalent:
\begin{enumerate}
\item[{\rm (i)}]
 $T$ is a factor of an automorphism of the form $\text{{\rm Id}}\times {\rm  Ergodic}$.
\item[{\rm (ii)}]
  There is an ergodic automorphism $(Y,\kappa,S)$ such that for $\PP$-a.e.\ $\gamma\in\Gamma$, the automorphism $(X,\nu_\gamma,T)$ is a factor of $(Y,\kappa,S)$.
\item[{\rm (iii)}]
 There is an  automorphism $(Y,\kappa,S)$ such that for $\PP$-a.e.\ $\gamma\in\Gamma$, the automorphism $(X,\nu_\gamma,T)$ is a factor of $(Y,\kappa,S)$.
  \end{enumerate}
\end{Thx}

The main point of Theorem \ref{theorem:f} is the implication (iii)$\Rightarrow$(ii): the existence of a common extension already guarantees the existence of an ergodic one.

For each fixed $\gamma$ in a set of full $\mathbb P$-measure, almost every ergodic component of the given extension still maps onto the ergodic system $(X,\nu_\gamma,T)$. However, the exceptional null set may depend on $\gamma$, and the family of factors under consideration can be uncountable. Thus, these individual statements do not by themselves justify choosing a single ergodic component that maps onto almost all ergodic components of $T$. The proof of this implication uses Austin’s results established in the Appendix. Theorem \ref{theorem:f} implies that an automorphism is enclosed if almost all of its ergodic components are Bernoulli: these components are all factors of a single Bernoulli shift of infinite entropy. This applies even when the component entropies take uncountably many values; see Example~\ref{e:ber}, cf.\ Remark~\ref{r:OrSh}.

Austin’s theorem below expresses enclosedness as $\bar d$-separability,\footnote{See also \cite{Ba-Ca-Kw-Op} and \cite{Ba-La} for some recent results on $d$-bar metric in dynamical context.} linking the common-extension formulation to a metric condition on the ergodic components.
When discussing $\bar d$-separability of ergodic components, we fix a process realization $(K^{\mathbb Z},\lambda,S)$ ($S$ stands for the left shift) of the original automorphism, with a compact metric alphabet $(K,d)$. All components are represented by the ergodic components of $\lambda$ on the same shift space. We use the $\bar d$-distance on shift-invariant measures defined in Section~\ref{s:dbar}.

\begin{Thx}[Austin's theorem]\label{t:TAustin} An automorphism
$T$ is enclosed if and only if   after removing a subset of measure zero of ergodic components, the remaining ergodic components yield a separable subset in the $d$-bar metric.
\end{Thx}

Enclosedness is preserved under factors, but even the Cartesian square of an enclosed automorphism need not be enclosed; see Remark \ref{r:CarPro}. Nevertheless, enclosedness is preserved under inverse limits, as a consequence of the $\bar d$-characterization in Theorem \ref{t:TAustin}.
\begin{Propx} \label{t:inv}The class of  enclosed automorphisms is closed under taking inverse limits. \end{Propx}
Some other basic properties and examples of enclosed  automorphisms are provided in Section~\ref{s:AC}. We also mention
the following relation with the theory of characteristic classes (i.e.\ non-trivial classes of automorphisms closed under taking factors and countable joinings) developed in \cite{Ka-Ku-Le-Ru}, \cite{Aa-Da-Ku-Le1}:
\begin{equation} \label{e:ch}
\mbox{If $T$ is enclosed and $T\in\mathcal F_{\text{ec}}$ for a characteristic class $\mathcal F$    then $T\in\mathcal F$,}
\end{equation}
where $\cf_{\rm ec}$ stands for the (characteristic) class of automorphisms whose a.a.\ ergodic components are in $\cf$. It is not hard to see that if $\cf$ is a characteristic class and $T\in\cf$ is enclosed then we can additionally claim that the automorphism $S$  in Theorem~\ref{theorem:f}~(ii) also belongs to $\cf$.\footnote{Indeed, by the theory of characteristic classes \cite{Ka-Ku-Le-Ru}, the largest $\cf$-factor of $S$ is also a common extension of $\mathbb{P}$-a.a. ergodic components of $T$.
}

A topological dynamical system is called {\em topologically enclosed}  if  each invariant measure yields a measure-theoretic  system which is enclosed.
Theorem~\ref{t:TAustin} also plays a role in proving the following characterization of the topological enclosedness.

\begin{Thx}\label{t:Ture}
The following statements are equivalent.
\begin{enumerate}
\item[{\rm (i)}]  A topological system $(X,T)$ is topologically enclosed.
\item[{\rm (ii)}]
The set  $M^e(X,T)$ of ergodic $T$-invariant measures is $d$-bar separable, where, for a fixed compatible metric $d$ on $X$,
$$
\bar d(\mu,\nu):=
\inf_{\rho\in J((T,\mu),(T,\nu))}
\int_{X\times X}d(x,y)\,d\rho(x,y).~\footnote{This is the process distance of Section~\ref{s:dbar} under the identification of each invariant measure with its image under the orbit embedding
$
X\ni x\longmapsto (T^n x)_{n\in\mathbb Z}\in X^{\mathbb Z}$.}$$
\item[{\rm (iii)}] All measures
from $M^e(X,T)$ yield automorphisms that have a common (ergodic) extension.
\end{enumerate}\end{Thx}

The second theme is an operator analogue of enclosedness. We weaken the factor requirement using joinings and their Markov operators, obtaining the notion of Markov enclosedness. Proposition~\ref{p:jjm} characterizes this property by an $L^2$-density condition involving joinings with ergodic systems.
Formally, we say that $T$ (acting on $\xbm$) is {\em Markov enclosed} if there exist  an ergodic automorphism $S$  and a joining $\rho\in J(S\times \text{Id}_{[0,1]},T)$ of $S\times {\rm Id}_{[0,1]}$ with $T$ such that
\beq \label{eq:defME}
L^2(X,\mu)\ominus L^2({\rm Inv}_\mu)\subset\ov{{\rm Im}(\Phi_\rho)},\eeq
where $\Phi_\rho$ stands for the Markov operator corresponding to $\rho$ and ${\rm Inv}_{\mu}$ denotes the sigma-algebra of invariant sets.
Clearly,
$$
\mbox{enclosedness $\Rightarrow$ Markov enclosedness.}
$$
In Theorem~\ref{t:AIkol}, we prove that each automorphism whose  a.a.\ ergodic components enjoy the Kolmogorov property is Markov enclosed and it is not necessarily enclosed, see Example~\ref{e:Kol}.
On the other hand,  Bernoullicity of a.e.\ ergodic component implies enclosedness, see Example~\ref{e:ber}.\footnote{Zero entropy Markov enclosed constructions which are not enclosed will be published elsewhere.}
The following result explains how Markov enclosedness is related to so called ergodic Markov quasi-images.

\begin{Propx}\label{p:jjm}
Assume that $T$ is an automorphism of $\xbm$. Then, the following conditions are equivalent.
\begin{enumerate}
\item[{\rm (i)}]
$T$ is  Markov enclosed.
\item[{\rm (ii)}]
\beq\label{Mproperty}
\ov{\rm span}\Bigg(\bigcup_{\rho\in J(R,T), R\in {\rm Erg}}{\rm Im}(\Phi_\rho)\Bigg)\ominus\C1=L^2({\rm Inv}_\mu)^\perp.~~\footnote{Note that when $R$ is ergodic and $f\in L_0^2(X,\mu)$ is $T$-invariant then $f\perp {\rm Im}(\Phi_\rho)$, see Remark~\ref{r:obraz}.}\eeq
\item[{\rm (iii)}]
There exist
an ergodic automorphism $S$ and a joining
$\rho'\in J({\rm Id}_{[0,1]}\times S,T)$ such that
$
\overline{{\rm Im}(\Phi_{\rho'})}=L^2(X,\mu).
$
One may use the same \(S\) as in \eqref{eq:defME}.

In particular, all enclosed automorphisms satisfy~(ii) and (iii).
\end{enumerate}
\end{Propx}

In other words, for Markov enclosed automorphisms, (ii) tells us that
the orthocomplement of the space generated by all ergodic Markov quasi-images is the space $L^2({\rm Inv}_\mu)\ominus\C1$.
While (iii) means that the enclosed automorphisms are exactly Markov quasi-images of automorphisms of the form ${\rm Id}\times {\rm Ergodic}$.
It follows that
the enclosedness properties are also related to the recent paper \cite{Go-Le-Ru}, where  a problem of covering $L^2$-space of a system by Markov quasi-images of ergodic automorphisms is studied. The latter problem is closely connected with the Boshernitzan problem of orthogonality of a fixed numerical sequence to the class of uniquely ergodic systems \cite{Co-Do-Se}, \cite{Go-Le-Ru}.

As a byproduct of Theorem~\ref{t:AIkol} we obtain a new criterion for the $K$-property (see Corollary~\ref{cor:K-B}):

{\it An automorphisms is $K$ if and only if it is a Markov quasi-image of a Berno\-ulli shift.}

\noindent
This provides a negative answer to the following question from \cite{FrLe}: whether a Markov quasi-image of a Bernoulli shift is a Bernoulli shift?

The third theme is the use of enclosedness in orthogonality problems. Theorem \ref{corollary:g} gives conditions under which orthogonality for uniquely ergodic systems extends to broader classes. Recall that given a bounded zero mean  sequence $\bfu:\N\to\C$ and a topological system $(X,T)$, the orthogonality  $(X,T)\perp\bfu$ means that $$\lim_{N\to\infty}\frac1N\sum_{n<N}f(T^nx)\bfu(n)=0$$ for all continuous observables $f:X\to\C$ and all $x\in X$. If $\mathcal{C}$ is a class of topological systems then we write $\mathcal{C}\perp \bfu$ if the orthogonality holds for all $(X,T)\in\mathcal{C}$.  Let us also recall that if $\cf$ is a characteristic class of automorphisms then by $\mathcal{C}_{\cf}$ we denote the class of topological systems all of whose invariant measures yield automorphisms belonging to $\cf$.
An important strengthening of the orthogonality $(X,T)\perp\bfu$ is the strong $\bfu$-MOMO property of $(X,T)$, namely, we require that for each increasing sequence $(b_k)\subset\N$, $b_{k+1}-b_k\to\infty$, we have
$$
\lim_{K\to\infty}\frac1{b_K}\sum_{k<K}\Big\| \sum_{b_k\leq n<b_{k+1}}\bfu(n)\cdot f\circ T^n\Big\|_{C(X)}=0,$$
for all $f\in C(X)$, see \cite{Ab-Ku-Le-Ru,Ka-Ku-Le-Ru}. By substituting $f=1$, we see that the strong $\bfu$-MOMO property requires a special short interval behavior of $\bfu$ itself. As shown in \cite{Ka-Ku-Le-Ru}, this required condition on $\bfu$ is equivalent to the vanishing of the first Gowers-Host-Kra seminorm:
\beq\label{e:ujeden}\|\bfu\|_{u^1}=0,\eeq which became a standard assumption when studying the $\bfu$-orthogonality problem.

Under assumption \eqref{e:ujeden}, Theorem \ref{corollary:g} transfers orthogonality from uniquely ergodic (UE) systems in $\mathcal C_{\mathcal F}$ to systems in $\mathcal C_{\mathcal F_{\rm ec}}$ whose visible invariant measures yield (Markov) enclosed automorphisms. Part (b) shows how structural information about the Furstenberg systems of $\bfu$ allows the enclosedness requirement to be restricted to characteristic factors.

Before we state Theorem~\ref{corollary:g}, recall that a measure $\nu\in M(X,T)$ is called {\em visible} from $x\in X$ if
$$
\frac1{N_j}\sum_{n=0}^{N_j-1}\delta_{T^n x}
\xrightarrow[j\to\infty]{w^*}\nu
$$
for some sequence $N_j\to\infty$. We denote the set of such measures by $V(x)$, and call a measure visible if it is visible from some point of $X$.
For the sequence $\bfu$, the notation $V(\bfu)$ has the same meaning: we regard a two-sided extension of $\bfu$ as a point of its shift orbit closure, with shift $S$. The systems $(S,\kappa)$, $\kappa\in V(\bfu)$, are the {\em Furstenberg systems} of $u$.
For a characteristic class $\mathcal H$ and an automorphism $(R,\eta)$, we denote by $\mathcal A_{\mathcal H}(R,\eta)$ the largest factor of $R$ belonging to $\mathcal H$ (identifying this factor with an $R$-invariant sub-sigma-algebra). For example, $\mathcal A_{{\bf \mathrm{ZE}}}(R,\eta)$ is the Pinsker factor of $R$. Further details are given in Sections \ref{s:joining17} and \ref{s:vismea}.

\begin{Thx}\label{corollary:g} Assume that \eqref{e:ujeden} is satisfied.\footnote{Note that \eqref{e:ujeden} is much stronger than our first assumption on the zero mean of $\bfu$: if we take $\bfu$ which is of the form $1^{a_1}(-1)^{a_2}1^{a_3}(-1)^{a_4}\ldots$ with slowly increasing $(a_k)$, then $\bfu\perp\,$UE (on longer and longer blocks of constant sign we apply uniform convergence of ergodic averages for uniquely ergodic systems) but clearly the subshift generated by $\bfu$ has only two ergodic measures, so it is enclosed. But then, if (a) were true for $\bfu$, we would obtain that $\bfu$ is orthogonal to the subshift it generates (which is obviously false).}
Let $\cf$ be a characteristic class. Assume that $({\rm UE}\cap \mathcal{C}_{\cf})\perp\bfu$.\footnote{\label{f:domomo} This condition guarantees that all uniquely ergodic systems in $\cf$ enjoy the strong $\bfu$-MOMO property, see \cite{Ab-Le-Ru}, \cite{Ka-Le-Ri-Te}.} \\
(a)  Then, for every topological system $(X,T)$ in $\mathcal{C}_{\cf_{\rm ec}}$
for which all visible measures
are Markov  enclosed, we have $(X,T)\perp \bfu$.\\
(b) Let $\mathcal{G}$ be another characteristic class. If for each $\kappa\in V(\bfu)$, $\ca_{\cf_{\rm ec}}(S,\kappa)\in \mathcal{G}$,
then  $(X,T)\perp \bfu$ for all systems $(X,T)\in\mathcal{C}_{\cf_{\rm ec}}$ whose $\ca_{\mathcal{G}}$-factors for all visible measures are Markov enclosed.
\end{Thx}

Denote by TC the class of topological dynamical systems with countably many ergodic measures
and denote by TE the class of topologically enclosed systems.
Of course, $\text{UE}\subset\text{TC}\subset\text{TE}$. Note also that a TE system can have uncountably many pairwise non-isomorphic measure-theoretic systems given by ergodic measures.
Under assumption~\eqref{e:ujeden}, Theorem~\ref{corollary:g}~(a) yields the following:
$$
({\rm UE}\cap\mathcal{C}_{\cf_{\rm ec}})\perp\bfu\;\Rightarrow ({\rm TC}\cap \mathcal{C}_{\cf_{\rm ec}})\perp\bfu\;\Rightarrow ({\rm TE}\cap \mathcal{C}_{\cf_{\rm ec}})\perp\bfu.
$$
In particular, we generalize
\cite[Proposition 6.11]{Go-Le-Ru}, where only the first implication has been proved.

Theorem~\ref{corollary:g} also holds for logarithmic averages, with
logarithmically visible measures and with $\kappa$ ranging over
$V^{\rm log}(\bfu)$. To apply part~(b) to the M\"obius function, take
$\cf=\mathbf{ZE}$, the class of zero-entropy automorphisms, and
$\cg=\mathbf{NIL}_\infty$. To define this latter class, recall that
an ergodic automorphism is called pro-nil, or an
$\infty$-step pro-nilsystem, if it admits a measure-theoretic
inverse-limit representation by ergodic nilsystems.
No uniform bound on their nilpotency steps is imposed. Then,
by $\mathrm{NIL}_\infty$, we denote the class of automorphisms
whose almost every ergodic component is pro-nil.
By extension, we also call the members of this class pro-nil.
Both $\cf$ and $\cg$ are ec-characteristic classes (see~\cite{Ka-Ku-Le-Ru} for the
finite-step classes and~\cite[Appendix~A]{Fr-Ho} for inverse limits).

The short-interval hypothesis holds for $\mob$ by the theorem of
Matom\"aki and Radziwi{\l}{\l} \cite{Ma-Ra}. Frantzikinakis and Host~\cite{Fr-Ho}
proved that every uniquely ergodic system of zero entropy is
logarithmically orthogonal to $\mob$. By their structure
theorem~\cite[Theorem~1.6]{Fr-Ho}, each $(S,\kappa)$ with
$\kappa\in V^{\rm log}(\mob)$ admits an extension whose ergodic
components have the form $N\times B$, with $N$ pro-nil and $B$
Bernoulli. The Pinsker factor of $N\times B$ is its $N$-coordinate.
Thus almost every ergodic component of the Pinsker factor
$\ca_{\cf}(S,\kappa)$ is a factor of a pro-nilsystem and is itself
pro-nil. Since pro-nilsystems have zero entropy, it follows that
$\ca_{\cf}(S,\kappa)=\ca_{\cg}(S,\kappa)$.

Part~(b) now gives $(X,T)\perp_{\rm log}\mob$ for every topological
system $(X,T)$ of zero entropy such that $\ca_{\cg}(T,\nu)$ is enclosed
for every logarithmically visible measure $\nu$. For instance, suppose
that for every ergodic invariant measure $\eta$, the largest pro-nil
factor of $(T,\eta)$ has discrete spectrum, with all eigenvalues in a
fixed countable subgroup $\Lambda\subset\T$. The ergodic rotation with
eigenvalue group $\Lambda$ is a common extension of these factors and
hence of almost all ergodic components of $\ca_{\cg}(T,\nu)$ for any
invariant $\nu$. In particular, if all ergodic measures yield weakly mixing systems,
their pro-nil factors are trivial and one can take $\Lambda=\{1\}$.

For logarithmic M\"obius orthogonality, the theorem of Huang, Tan and
Xu~\cite{Hu-Ta-Xu} substantially strengthens this criterion for
invariant measures. In our terminology, it reduces the enclosedness
requirement from the \emph{entire pro-nil factor} $\ca_{\cg}(T,\nu)$
to its \emph{first step}, the relative Kronecker factor
\[
   \ck_{\rm rel}(T,\nu)
      =\ca_{\mathbf{DISP}_{\rm ec}}(T,\nu)
      =\ca_{\mathbf{NIL}_1}(T,\nu).
\]
Here $\mathrm{NIL}_1:=\mathrm{DISP}_{ec}$.
In the example above, their theorem allows us to drop the assumption
that the maximal pro-nil factors have discrete spectrum. It suffices
that their eigenvalues all lie in the fixed countable subgroup
$\Lambda\subset\T$, regardless of their higher-step structure.

Huang, Tan and Xu formulate their hypothesis as \emph{almost countable
spectrum}. For each $\nu\in M(X,T)$, this means that a countable set
$\Lambda_\nu\subset\T$ contains the eigenvalues of almost every ergodic
component of $\nu$. This holds precisely when $\ck_{\rm rel}(T,\nu)$ is
enclosed or, equivalently, when $\ck_{\rm rel}(T,\nu)=\ck(T,\nu)$.
By Theorem~\ref{thm:mainMS}, imposing
this condition for every invariant measure is equivalent to countability
of the union of the eigenvalue groups over all ergodic invariant
measures.


We will establish the following  short interval extension of Huang-Tan-Xu's theorem in Section~\ref{s:Hu-Xu}.

\begin{Thx}\label{t:hutaxu1} Let $(Y,S)$ be any topological system of zero entropy.
If for each $\nu\in M(Y,S)$, we have $\ck_{\rm rel}(S,\nu)=\ck(S,\nu)$, then
$$
\lim_{H\to\infty}\limsup_{M\to\infty}\frac1{\log M}\sum_{m\leq M}\frac1m\Big\|\frac1H\sum_{h\leq H}\mob(m+h)\cdot g\circ S^{m+h}\Big\|_{C(Y)}=0$$
for all $g\in C(Y)$.
In particular, $\mob\perp_{\rm log} (Y,S)$ (this latter statement was proved in~\cite{Hu-Ta-Xu}).
\end{Thx}
We note that the assertion is equivalent to the logarithmic strong $\mob$-MOMO of $(Y,S)$, see~\cite{Ka-Le-Ri-Te}.
In~\cite[Theorem 1.1]{Go-Le-Ru1}, it is shown that logarithmic strong $\mob$-MOMO property implies (uniform) M\"obius orthogonality along a subsequence of full logarithmic density. Therefore, it follows immediately from Theorem~\ref{t:hutaxu1} (see also Remark~\ref{r:ACequiv}) that we have the following.
\begin{Corx} \label{c:Sdensity}
Let $(X,T)$ be a topological system of zero entropy such that the union of the groups of eigenvalues for automorphisms $(T,\nu)$, $\nu\in M^e(X,T)$, is countable. Then there exists $A=A(X,T)\subset \mathbb{N}$ of full logarithmic density such that, for all $f\in C(X)$,
\[
\lim_{A \ni N\to\infty}\left\|\frac{1}{N}\sum_{n\leq N}\mob(n)\cdot f\circ T^n \right\|_{C(X)}=0.
\]
In other words, M\"obius orthogonality holds along a subsequence of $N$ of full logarithmic density (for all continuous observables and uniformly in points in $X$).
\end{Corx}

\section{Preliminaries}\label{s:prel}
\subsection{Joinings}\label{s:joining17}
All automorphisms are assumed to act on standard probability spaces. If $R$ is such an automorphism acting on $\zdk$, we also write it as $(Z,\cd,\kappa,R)$ or $(Z,\kappa, R)$ (or $(R,\kappa)$) or even $R$ if no confusion arises.

If $R_i$ is an automorphism of $(Z_i,\cd_i,\kappa_i)$, $i=1,2$, then each $R_1\times R_2$-invariant measure $\rho$ with the marginals $\kappa_1$, $\kappa_2$, respectively,  is called a {\em joining} of $R_1$ and $R_2$: $\rho\in J(R_1,R_2)$. It yields a Markov operator $\Phi_\rho \colon L^2(Z_1,\kappa_1)\to L^2(Z_2,\kappa_2)$ determined by
$$
\int_{Z_1\times Z_2} f_1\ot f_2\,d\rho=\int_{Z_2}\Phi_\rho(f_1)f_2\,d\kappa_2\text{ for }f_i\in L^2(Z_i,\kappa_i),i=1,2,$$
and satisfying $U_{R_2}\circ\Phi_\rho=\Phi_\rho\circ U_{R_1}$ ($U_{R_i}(f_i)=f_i\circ R_i$),
\beq\label{jo2}\Phi_\rho \raz=\Phi_\rho^\ast\raz=\raz\text{ and }[f\geq0\Rightarrow\Phi_\rho(f)\geq0].\eeq
And vice versa: if $\Phi \colon L^2(Z_1,\kappa_1)\to L^2(Z_2,\kappa_2)$ is equivariant with $R_1$ and $R_2$ and satisfies the Markov properties \eqref{jo2}, then $\Phi=\Phi_\rho$ for a unique $\rho\in J(R_1,R_2)$. Recall that two automorphisms $R_1,R_2$ are (Furstenberg) {\em disjoint} if their only joining is the product measure; we then write $R_1\perp R_2$. Given a countable family $R_i$ of automorphisms of $(Z_i,\cd_i,\kappa_i)$, $i\geq1$, we define the set $J(R_1,R_2,\ldots)$ of joinings as the set of all $R_1\times R_2\times\cdots$-invariant measures having the projections $\kappa_i$ for each $i\geq 1$.

Given an automorphism $R$ acting on $\zdk$, we identify factors with invariant sub-sigma-algebras of $\mathcal{D}$.

Any class (closed under isomorphism) of automorphisms closed under factors and (countable) joinings is called {\em characteristic}.
From now on, $\cf$ will always stand for a characteristic class.

Every automorphism $R$ acting on a standard probability space $(Z,\mathcal{D},\kappa)$ possesses a largest (and hence unique) factor lying in $\mathcal{F}$ \cite{Le-Pa-Th,Ru}; we denote this factor by $\mathcal{A}_{\mathcal{F}}(R)$. A crucial property of $\ca_{\cf}(R)$ is that whenever $R'$ (acting on $(Z',\cd',\kappa')$) belongs to $\cf$, we have $\int f\ot f'\,d\rho=\int \EE(f|\ca_{\cf}(R))\ot f'\,d\rho$ for each $\rho\in J(R,R')$, $f\in L^2(Z,\kappa)$ and $f'\in L^2(Z',\kappa')$, e.g.\ \cite{Ka-Ku-Le-Ru}.

Note moreover that if $\rho\in J(R_1,R_2)$ and $f_1\in L^2(\ca_{\cf}(R_1))$ then $\Phi_\rho(f_1)\in L^2(\ca_{\cf}(R_2))$. Indeed, this follows from the fundamental theorem on non-disjointness \cite{Le-Pa-Th} that $\Phi_\rho(f_1)$ belongs to the $L^2$-space of a common factor of $R_2$ and a certain infinite self-joining of $R_1|_{\ca_{\cf}(R_1)}$ (the latter is an element of $\cf$ and therefore the common factor is in $\cf$). It follows that each characteristic class is closed under taking Markov quasi-images:
\begin{Cor}\label{brawo}
If $R_1\in \cf$, $\rho\in J(R_1,R_2)$, with $\Phi_\rho$ having dense image, then $R_2\in\cf$.
\end{Cor}

Note also that each characteristic class is closed under taking arbitrary joinings, meaning that whenever $R$ acting on $\zdk$ contains a (possibly uncountable) family $\cd_i$, $i\in I$, of factors which are in $\cf$, and $\cd=\bigvee_{i\in I}\cd_i$, then $R\in \cf$. Indeed, consider $\ca_{\cf}(R)$ which is an element in $\cf$.

\begin{Remark} Note that an automorphism $R$ is enclosed if and only if after removing a negligible set of ergodic components, there exists a joining of the remaining ones.
\end{Remark}

The class $\DISP$ of discrete spectrum automorphisms is clearly characteristic. Hence, for each automorphism $R$, there is the largest factor $\ck(R):=\ca_{\DISP}(R)\subset\mathcal{D}$ with discrete spectrum. The $L^2$ space of that factor is generated by all eigenfunctions of the Koopman operator $U_R$, $U_R(f)=f\circ R$. This factor is called the {\em Kronecker factor} of $R$. We will also consider a larger factor, so called {\em relative Kronecker factor} over the sigma-algebra ${\rm Inv}_\kappa$ of invariant sets. Following \cite{Aa-Da-Ku-Le1}, the $L^2$ space of this factor is generated by bounded functions $F\in L^2(\kappa)$ which satisfy $U_R(F)=f\cdot F$, where $f$ is $R$-invariant and $|f|=1$. This factor will be denoted by $\ck_{\rm rel}(R)$ (and it is equal to $\ca_{\DISP_{\rm ec}}(R)$) and it is studied in detail in \cite{Aa-Da-Ku-Le1} (it is a particular case of a general relative discrete spectrum theory, see \cite{Fu}, \cite{Zi}).

\subsection{Ergodic components}
Assume now  that $T$ is an automorphism of $\xbm$,  and let
$\mathcal I(T)={\rm Inv}_\mu$ denote
the sigma-algebra of all $T$-invariant subsets from $\cb$.
Denote also
$$
(\baX,\ov{\cb},\bamu):= (X,\mathcal B,\mu)/\mathcal I(T),
$$
whence $T|_{{\rm Inv}_\mu}=\text{Id}_{\baX}$.
Let
\beq\label{edecomp}
\mu=\int_{\baX}\mu_{\bax}\,d\bamu(\bax)
\eeq
stand for the {\em ergodic decomposition} of $(T,\mu)$.
The following two results have been proved in \cite{Aa-Da-Ku-Le1}.

\begin{Prop}\label{c:jon17}
Assume that $(X,\mu,T)$ is an automorphism. Assume moreover that $\bamu$-a.a.\ ergodic components $(T,\mu_{\bax})$ are isomorphic to a certain ergodic automorphism $R$.
Then $T$ is isomorphic to $\text{{\rm Id}}_{\baX}\times R$.
\end{Prop}

\begin{Prop}\label{p:random-factor?}
Let $(X,\mu,T)$ be an automorphism.
Suppose that $(Y,\nu,R)$ is an ergodic automorphism so that almost every ergodic component  of
$(X,\mu,T)$ (as in \eqref{edecomp}) is a factor of $(Y,\nu,R)$, then  $(X,\mu,T)$ is a factor of $(\baX\times Y,\widebar\mu\otimes\nu,\text{{\rm Id}}\times R)$.
\end{Prop}

\subsection{Mutual spectral singularity}
\label{f:spectral}
Given an automorphism $T$ acting on $\xbm$ and $f\in L^2\xbm$, the measure $\sigma_f$ on $\Bbb T$ whose Fourier transform is $\widehat{\sigma}_f(n)=\int_Xf\circ T^n\cdot\ov{f}\,d\mu$ for all $n\in\Z$, is called the {\em spectral measure} of $f$. Among spectral measures there are maximal ones (with respect to the absolute continuity relation). All maximal spectral measures are equivalent and their type is called the {\em maximal spectral type} of $T$. A classical fact in spectral theory is that, for each $f,g\in L^2\xbm$,
\beq\label{mutualsing}
\mbox{if $\sigma_f\perp \sigma_g$, then $f\perp g$.}\eeq
We will also need the following well-known fact.

\begin{Lemma}\label{l:mutualsing}
Assume that $T$ is an automorphism of $\xbm$ and let $\mu=\int_{\widebar X}\mu_{\widebar x}\,d\widebar \mu(\widebar x)$ be the ergodic decomposition of $\mu$.
Then, for each $g\in L^2\xbm$,
\begin{equation}\label{rozk_spektr}
\sigma_g=\int \sigma_{g,\widebar x}\, d\widebar \mu(\widebar x),
\end{equation}
where $\sigma_{g,\widebar x}$ stands for the spectral measure of $g$ for the automorphism $(T,\mu_{\widebar x})$.\end{Lemma}
\begin{proof}
Note that the map $\widebar x\mapsto \sigma_{g,\widebar x}$ is measurable (cf.\ \cite{Be-Go-Ru}). Since
\begin{multline*}
\int_{\T} z^n\,d\sigma_g=\int_X g\circ T^n\cdot\ov{g}\,d\mu\\
=\int_{\baX}\Big(\int_X g\circ T^n\cdot\ov{g}\,d\mu_{\widebar x}\Big)\,d\widebar\mu(\widebar x)=\int_{\baX}\Big(\int_{\T} z^n\,d\sigma_{g,\widebar x}\Big)\,d\widebar\mu(\widebar x),
\end{multline*}
for each $j\in L^2(\sigma_g)$, we have $\int j(z)\,d\sigma_g(z)=\int\Big(\int j(z)\,d\sigma_{g,\widebar x}\Big)\,d\widebar\mu(\widebar x)$.
\end{proof}

\begin{Remark} \label{r:obraz} Assume that $T$ acting on $\xbm$ is ergodic and let $R$ act on $\zdk$. Let $\rho\in J(T,R)$. Then, for each $f\in L^2_0\xbm$ and $g\in L^2\zdk$, $g\circ R=g$, we have $\Phi_\rho(f)\perp g$. Indeed, $\sigma_{\Phi_\rho f}\ll \sigma_f$, so $\sigma_{\Phi_\rho f}$ has no atom at~1 (since, by ergodicity, $\sigma_f$ has no atom there), while $\sigma_g$ is  supported by $\{1\}$, so the claim follows from~\eqref{mutualsing}.\end{Remark}

\subsection{Visible measures and Furstenberg systems} \label{s:vismea} Let $T$ be a homeomorphism of a compact metric space $X$. By $M(X,T)$ we denote the set of $T$-invariant probability (Borel) measures and let $M^e(X,T)$ denote the subset of ergodic measures.  Given $x_0\in X$, by $V(x_0)$, we denote the subset of measures $\nu$ for which $x_0$ is quasi-generic, that is (for some $(N_k)$)
$$\lim_{k\to\infty}\frac1{N_k}\sum_{n<N_k}\delta_{T^nx_0}= \nu$$
(convergence in the weak$^*$-topology). By compactness, $V(x_0)$ is non-empty. We have $V(x_0)\subset M(X,T)$ and the members of $V(x_0)$ are called measures {\em visible from} $x_0$. Hence $M(X,T)$ (as well as $M^e(X,T)$) is always non-empty and when it reduces to one measure, we call $(X,T)$ {\em uniquely ergodic}.

Given a bounded sequence $\bfu:\N\to\C$ (which we can always extend to a two-sided sequence, say, by the formula $\bfu(-n)=\bfu(n)$) we can consider the corresponding subshift $X_{\bfu}:=\overline{\{S^k\bfu\colon k\in\Z\}}$ on which we let the natural leftward shift $S$
act. By a {\em Furstenberg system} (automorphism), we mean any measure-theoretic system $(X_{\bfu},\kappa,S)$, where $\kappa\in V(\bfu)$. Note also that any $\kappa\in V(\bfu)$ yields a stationary process $(\pi_n)_{n\in\Z}$, with $\pi_n=\pi_0\circ S^n$, where $\pi_0: X_{\bfu}\to\C$ stands for the projection on the zero coordinate.

\section{On the enclosedness property}\label{s:AC}

\subsection{Basic properties and examples of enclosed automorphisms}\label{ss:Tim's}
Prior to an overview of examples and counterexamples, let us give some general properties of the class of enclosed automorphisms.
First of all, notice that an automorphism is enclosed if and only if  its aperiodic part is enclosed (e.g.\ use Proposition~\ref{c:jon17} to periodic parts). So, in what follows, we tacitly assume that we consider only the aperiodic case.

\begin{Prop}\label{p:inac}
\begin{enumerate}
\item[{\rm (A)}] The class of enclosed automorphisms is closed under taking factors.
\item[{\rm (B)}] Let $T$ be an automorphism.
The following are equivalent.
\begin{enumerate}
\item[{\rm (i)}] $T$ is enclosed.
\item[{\rm (ii)}]
There is a set of full measure of ergodic components of $T$ having  a common ergodic extension.
\item[{\rm (iii)}]
 There is a countable set of ergodic components $(T,\mu_{\ov{x}_i})$, $i\geq1$ and $\rho\in J^e((T,\mu_{\ov{x}_1}),(T,\mu_{\ov{x}_2}),\ldots)$ such that $T$ is a factor of the product $\text{{\rm Id}}\times (\prod_{i\geq1}(T,\mu_{\ov{x}_i}),\rho)$.
\end{enumerate}
\item[{\rm (C)}] If $T\in \cf_{\rm ec}$ and  $T$ is enclosed then $T\in\cf$.

\end{enumerate}
\end{Prop}
\begin{proof}(A): This is obvious.

(B): (ii) $\Rightarrow$ (i) This implication follows from Proposition~\ref{p:random-factor?}.

(i) $\Rightarrow$ (ii) This follows from the fact that ergodic components of a factor are isomorphic to factors of ergodic components.

(ii) $\Rightarrow$ (iii) (This is standard and follows from the separability of the space $(\cb,\mu)$, but we provide a proof for completeness.) We need to prove that given an automorphism $R$ acting on $\zdk$ and a family of factors $\ce_i\subset\cd$, $i\in I$, generating $\cd$, we can find a countable $I_0\subset I$ such that $\bigvee_{i\in I_0} \ce_i=\cd$. For this aim, note that $\cs:=\bigcup_{i\in I}\ce_i$ is closed under taking complement, so the semi-ring $\widetilde\cs$ generated by $\cs$ consists of finite intersections of elements from $\cs$. Then the corresponding algebra $\ca(\widetilde{\cs})$  consists of finite disjoint unions of sets from  $\widetilde\cs$. Since the space $(\cd,\kappa)$ (sets are considered modulo measure $\kappa$) is separable, we can choose a countable subset $\{F_j\}_{j\geq1}$ dense in $\ca(\widetilde\cs)$. By the form of the sets $F_j$, it follows that there exists a countable set $I_0\subset I$ such that $F_j\in  \bigvee_{i\in I_0}\ce_i$ for all $j\geq1$. Since $\cd$ is the closure of $\ca(\widetilde{\cs})$, the set $\{F_j\colon j\geq1\}$ is also dense in $(\cd,\kappa)$ and the claim follows.

We apply this to the factor $\cd_0\subset\cd$ of a common extension $R$ acting on $\zdk$ given by (ii) (generated by a selected full  measure set of ergodic components) and then apply (ii)$\Rightarrow$(i).

(iii) $\Rightarrow$ (i) This follows straightforwardly from the definition of enclosedness.

(C): This follows from~(B)(iii) since $T\in \cf_{\rm ec}$ is a factor of  $Id\times R$, where $R=(\prod_{i\geq1}(T,\mu_{\ov{x}_i}),\rho)$ for an ergodic joining $\rho$  of a family of $T$-ergodic components
$(T,\mu_{\ov{x}_i})\in \cf$, $i=1,2,\dots$.
Hence, $R\in \cf$.
This implies, in turn, that $T\in \cf$.
\end{proof}

\begin{Example}\label{ex:triv} Denote by $\mathcal{T}=\{T_i\}_{i\in I}$ the family of ergodic components of an automorphism $T$ of a standard probability space.

(i) If $|\mathcal{T}|\leq\aleph_0$ then $T$ is enclosed (consider any ergodic joining of $T_i$s).

(ii)
If every conull family of $\mathcal{T}$ contains an uncountable subfamily of pairwise disjoint nontrivial systems, then $T$ is not enclosed.
\footnote{Otherwise, in the $L^2$-space of the common extension $S$ (see Proposition~\ref{p:inac}), the automorphisms $T_i$ are represented by pairwise orthogonal $L^2$-subspaces which contradicts separability. In particular, by \cite{Go-Le-Ru}, the only enclosed automorphisms disjoint with all ergodic automorphisms are identities.}
\end{Example}

\begin{Example} \label{e:ber}Let each ergodic component of an automorphism $(X,\mu,T)$ be Bernoulli.
Then $T$ is enclosed.
Indeed, each ergodic component is a factor of the Bernoulli shift of infinite entropy.
\end{Example}

\begin{Remark} \label{r:OrSh}
A similar argument shows that the Bernoulli measures on the space $(K^{\Z},S)$
is $d$-bar separable.
In \cite{Ba-Ca-Kw-Op}, it was proved that the Kolmogorov measures form a closed set. However, the set of Kolmogorov measures on the three-symbol shift is nonseparable in $ d$-bar metric, even at a fixed entropy. Indeed, Ornstein and Shields (\cite{Or-Sh}, concluding remark~5) constructed an uncountable family of such measures with pairwise $d$-distances bounded below by a positive constant.\end{Remark}

\begin{Example}\label{e:Kol} The result presented in Example~\ref{e:ber} is no longer true if we assume that the ergodic components are merely Kolmogorov. Indeed, let $\Omega=\{0,1\}^{\N}$ which we consider with Bernoulli measure $m=(\frac12(\delta_0+\delta_1))^{\otimes\N}$. Ornstein and Shields in \cite{Or-Sh} construct a family $\nu_\omega$, $\omega\in\Omega$, of Kolmogorov measures  on the shift $(\{e,f,s\}^{\Z},S)$ such that there exists $\vep_0>0$ for which
\beq\label{os}\bar d(\nu_\omega,\nu_{\omega'})\geq\vep_0\text{ whenever the set } \{n\in\N\colon \omega(n)\neq\omega'(n)\}\text{ is infinite}.\eeq It is not hard to see that the map $\omega\mapsto \nu_\omega$ is Borel. We define a measure $\rho$ on $\Omega\times  \{e,f,s\}^{\Z}$ by setting
\beq\label{reos}\rho=\int_\Omega \delta_{\omega}\otimes\nu_\omega\,dm(\omega).\eeq
Clearly, this measure is $T$-invariant, where $T={\rm Id}_\Omega\times S$. Moreover, \eqref{reos} represents the ergodic decomposition of $(T,\rho)$. Note that removing any set of $m$-zero measure of ergodic components, leaves the remaining set of components uncountable.
Hence, by \eqref{os} and Theorem~\ref{t:TAustin}, $(T,\rho)$ is not enclosed.
\end{Example}

\begin{Example}\label{e:e2} Assume that $\mu=\int_{\ov{X}}\mu_{\ov{x}}\,d\ov{\mu}(\ov{x})$ is the ergodic decomposition of an automorphism $T\in\cf_{\rm ec}$ and let $\ov{X}=\bigsqcup_{j\geq1}\ov{X}_j$ be a (measurable) countable partition of $\ov{X}$ such that, for each $j\geq1$ all ergodic components $(T,\mu_{\ov{x}})$, $\ov{x}\in \ov{X}_j$, are isomorphic to an (ergodic) automorphism $S_j\in\cf$. Take any ergodic joining $(S_1\times S_2\times\ldots,\rho)$ which is still an element of $\cf$. Then a.a.\ $(T,\mu_{\ov{x}})$ are factors of this joining and therefore $T$ is  $\cf$-enclosed: using Proposition~\ref{p:random-factor?}, see also Proposition~\ref{c:jon17}, we see that $T$ is a factor of $Id\times R$ with $R\in\cf$, so $T$ also belongs to $\cf$.)\end{Example}
This example might suggest that enclosedness is the countability of ergodic components up to isomorphism, however this is not the case as the following two examples show (another example comes from Example~\ref{e:ber} in which different components are Bernoulli with different entropies).

\begin{Example}\label{e:e21}
Assume that we have a family $\{R_n\}$ of weakly mixing automorphisms defined on $\zdk$ which are pairwise disjoint and all of them enjoy the PID property \cite{Ju-Ru} (for example, $R_n=R^n$, $n\geq1$, where $R$ has the MSJ property).
Given a set $A\subset\N$, let $R_A$ denote for the Cartesian product
$$
R_A:=\prod_{n\in A}R_n\text{ considered with product measure.}$$
We obtain an uncountable family of automorphisms which have a common ergodic  extension, namely $\prod_{n\geq1}R_n$.
It follows from our assumptions that if $A\ne B$ then  $R_A$ and $R_B$ are not isomorphic (cf.\ Proposition 5.3 in \cite{Ju-Ru}).
Let $\Omega=\{0,1\}^{\N}$ considered with the Bernoulli  measure $\la:=\{0.5,0.5\}^{\otimes\Bbb N}$.
Then for $\la$-a.a. $\omega=(\omega_n)\in \Omega$, the support $A_\omega:=\{n\in\Bbb N\colon \omega_n\ne 0\}$ of $\omega$ is infinite.
Define now
an automorphism $T$ of the product space $(\Omega,\la)\ot(Z^{\N},\kappa^{\ot\N})$
by setting
$$
T(\omega,(z_n)_{n=1}^\infty):= (\omega,(R_{k_n}z_n)_{n=1}^\infty),
$$
where $\{k_1,k_2,\ldots\}=A_{\omega}$ and $k_1<k_2<\cdots$.
It is not hard to see that $(\Omega,\lambda)$ is identified naturally with the space of ergodic components of $T$ and for a.e. $\omega\in \Omega$, the corresponding (to $\omega$) ergodic component is isomorphic to $R_{A_\omega}$.
Thus, the family of ergodic components of $T$ admits (a.e.) a common extension.
Hence, $T$ is enclosed.
On the other hand, two ergodic components corresponding to $\omega$ and $\omega'$ respectively are isomorphic if and only if
 $A_\omega=A_{\omega'}$, i.e. $\omega=\omega'$.
 Hence, uncountably many ergodic components of $T$ are pairwise non-isomorphic.
\end{Example}

\begin{Example}\label{e:e21'} In the previous example, all ergodic components of $T$ are weakly mixing.
It is possible to construct a similar example  whose ergodic components have pure point spectrum.
For instance, fix a countable family $\{\lambda_n\colon n\in\Bbb N\}$ of  rationally independent irrationals (i.e.\ $1,\lambda_1, \lambda_2,\ldots$ are linearly independent over $\Q$.
Let $R_n$ stand for the $\lambda_n$-rotation on the circle.
Utilizing this new family $\{R_n\}_{n\in\Bbb N}$, we
repeat the construction from Example~\ref{e:e21} almost literally.
Then the corresponding  (to the new family) transformation $T$ is enclosed, it has uncountably many ergodic components, each of which has pure point spectrum.
Hence $T\in {\rm{\bf{DISP}}}_{\rm ec}$.
By Proposition~\ref{p:inac}(C), $T\in {\rm{\bf{DISP}}}$.
\end{Example}

\begin{Remark} We note that though the automorphism $T$ in Example~\ref{e:e21} and Example~\ref{e:e21'} has uncountably many pairwise non-isomorphic ergodic components, $T$
is isomorphic to the inverse limit of a sequence of automorphisms with finitely many ergodic components.
Indeed, for $N\in\Bbb N$, let $\Omega_N:=\{0,1\}^N$,
$\lambda_N:=\{0.5,0.5\}^{\otimes N}$.
Given $\omega\in\Omega_N$, let
$$
A_\omega:=\{n\in\{1,\dots,N\}\colon \omega_n\ne 0\}.
$$
We enumerate the elements of $A_\omega$ as follows:
$k_1(\omega)<k_2(\omega)<\cdots<k_{r(\omega)}(\omega)$, where  ${r(\omega)}$ is the cardinality of
$A_\omega$.
We now define a probability space $(X_N,\mu_N)$ in the following way:
$$
X_N:=\{(\omega,y)\colon \text{for all }\omega\in\Omega_N, y\in Z^{r(\omega)} \},\quad\mu_N:=\int_{\Omega_N} \delta_\omega\otimes \kappa^{\otimes r(\omega)}\,d\lambda_N(\omega).
$$
Next, we define an automorphism $T_N$ of $(X_N,\mu_N)$ by setting
$$
T_N(\omega,(z_n)_{n=1}^{r(\omega)}):= (\omega,(R_{k_n(\omega)}z_n)_{n=1}^{r(\omega)}).
$$
(Note that $T_N$ is not aperiodic, since $((0,\ldots,0),\ast)$ is a fixed point of $T_N$, but the inverse limit $T$ is aperiodic.) Of course, $T_N$ has finitely many  ergodic components.
The space of  these components is identified with  $\Omega_N$.
Consider the natural projections
$$
\pi_N \colon X_{N+1}\ni \big(\omega,(z_n)_{n=1}^{r(\omega)}\big)\mapsto \big(\omega|_{\{1,\dots,N\}},
(z_n)_{n=1}^{
r(\omega|_{\{1,\dots,N\}})}
\big)\in X_N,
$$
$N\in\Bbb N$.
Then $\mu_{N+1}\circ \pi_N^{-1}=\mu_N$  and $\pi_N T_{N+1}=T_N\pi_N$ for each $N$.
Thus, an inverse sequence of dynamical systems
$$
\begin{CD}
(X_1,\mu_1,T_1) @<\pi_1<< (X_2,\mu_2,T_2) @<\pi_2<< \cdots
\end{CD}
$$
is well defined.
It is straightforward to verify that the inverse limit of this system is $(X,\mu, T)$ from Example~\ref{e:e21}
or Example~\ref{e:e21'}.
\end{Remark}



\subsection{Ergodic decomposition of Rokhlin extensions and enclosedness}

In this subsection we provide a class of Rokhlin extensions which are enclosed.
Let $G$ be  a locally compact second countable group and let $H$ be a co-compact
subgroup in the center of $G$.
It follows that $G$ is unimodular.
By $\lambda_G$ we denote a Haar measure on $G$.
Let $\cs=(S_g)_{g\in G}$ be a continuous action of  $G$ on a compact metric space $Y$.
Denote by $M(Y,\cs)$ and $M(Y, \cs|H)$ the simplices of $G$-invariant
 and $H$-invariant probability measures  on $Y$, respectively.
 Of course, the quotient group $G/H$ acts naturally on $M(Y, \cs|H)$:
 $$
 \nu\circ (gH):=\nu\circ S_g.
 $$
The following claim is well known.

\begin{Lemma}\label{l.an}
The mapping
$$
M(Y,\cs|H)\ni \nu\mapsto \int_{G/H}\nu\circ (gH)\,d\lambda_{G/H}(gH)\in M(Y, \cs)
$$
is a continuous affine surjection.
\end{Lemma}

Moreover, given $\nu\in M^e(Y, \cs|H)$, let $G_\nu:=\{g\in G\colon \nu\circ g=\nu\}$.
Then $G_\nu$ is a co-compact subgroup of $G$ because
this subgroup contains $H$.
The composition $\nu\circ (G_\nu g)$ is well defined for each $g\in G$.
Of course,
$$
\nu\circ (G_\nu g)=\nu\circ gH
$$
 and $\nu\circ (G_\nu g)\perp \nu\circ (G_\nu g_1)$
whenever $gg_1^{-1}\not\in G_\nu$.
It follows that if
\begin{equation}\label{999}
\rho:=\int_{G_\nu\backslash G}\nu\circ z\,d\lambda_{G_\nu\backslash G}(z)
\end{equation}
then $\rho\in  M(Y, \cs|H)$ with~(\ref{999}) being its ergodic decomposition, $\nu\circ z\in M^e(Y,\cs|H)$ for each $z\in G_\nu\backslash G$.
Moreover, $\rho\in M^e(Y,\cs)$.

Assume that $T$ is a uniquely ergodic homeomorphism of a compact metric space $X$.
Denote by $\mu$ the unique ergodic $T$-invariant Borel probability measure on $X$.
Suppose that the above action $\cs$ is additionally uniquely ergodic.
Denote by $\nu$ the corresponding unique ergodic $\cs$-invariant probability measure on $Y$.
Fix a continuous cocycle $\phi \colon X\to G$.
Suppose that $\phi$ is $H$-regular, i.e.\ there is a Borel mapping $a \colon X\to G$
such that the cocycle $\psi:= a\circ T \cdot \phi  \cdot  a^{-1}$ of $T$ takes its values in $H$
and is ergodic (as an $H$-valued cocycle of $T$).
We define a homeomorphism  $T_{\phi, \cs} \colon X\times Y\to X\times Y$ by setting
$$
T_{\phi, \cs}(x,y):=(Tx, S_{\phi(x)}y).
$$
Our purpose is to prove the following theorem.

\begin{Th}\label{t:sm}
Under the aforementioned assumptions,
\begin{equation}\label{eq:cat}
M^e(X\times Y,T_{\psi,\cs})=\{\mu\otimes \kappa\colon\kappa\in  M^e(Y,\cs|H)\}
\end{equation}
and
the dynamical systems $(X\times Y, \alpha, T_{\phi, \cs})$,  $\alpha\in M^e(X\times Y, T_{\phi, \cs})$, are pairwise isomorphic.  In particular, $T_{\phi,\cs}$ is enclosed.
\end{Th}

\begin{proof}
First of all, consider a Borel mapping
$$
Q \colon X\times Y\ni (x,y)\mapsto(x,S_{a(x)}y)\in X\times Y.
$$
A straightforward verification yields that $QT_{\phi, \cs}Q^{-1}=T_{\psi, \cs}$.
Therefore, it suffices to describe the extremal points of the simplex $M(X\times Y, T_{\psi, \cs})$.
Since $T$ is uniquely ergodic, the first coordinate projection of every measure $\rho\in M(X\times Y, T_{\psi, S})$ is $\mu$.
On the other hand, the Mackey action  associated with $(X, T,\psi)$ is
the $G$-action by rotations on the quotient group $(G/H, \lambda_{G/H})$, where $\lambda_{G/H}$ is the Haar measure on $G/H$.
Denote this action by $\mathcal{W}=(W_g)_{g\in G}$.
It follows from Proposition~6~in \cite{Da-Le} that there is an affine isomorphism
$\Lambda$ of the simplex $M(G/H\times Y, \mathcal{W}\times \cs)$ onto the simplex
$M(X\times Y, T_{\psi, \cs})$\footnote{We use here the fact that $\mathcal{W}$  is uniquely ergodic on $G/H$.}.
Take $\rho\in M(G/H\times Y, \mathcal{W}\times \cs)$.
Since $\mathcal{W}$ is a factor of the dynamical system $(G/H\times Y, \mathcal{W}\times \cs,\rho)$,
it follows that  there exists a unique measure  $\kappa\in M(Y,\cs|H)$ such that $(G/H\times Y, \mathcal{W}\times \cs,\rho)$ is induced  (in G.~Mackey sense) from a dynamical system $(Y, \kappa, \cs|H)$, i.e.
$$
\rho=\int_{G/H}\delta_{gH}\otimes(\kappa\circ(gH))\,d\lambda_{G/H}(gH).
$$
It follows from the proof of  Proposition~6 in \cite{Da-Le} that
$\Lambda(\rho)=\mu\otimes\kappa$.
On the other hand, the mapping
$$
\Omega \colon M(G/H\times Y, \mathcal{W}\times \cs)\ni\rho\mapsto\kappa\in M(Y,\cs|H)
$$
is an affine isomorphism.
Hence, $\Lambda\circ \Omega^{-1}$ is an affine isomorphism of $M(Y,\cs|H)$
onto $M(X\times Y,T_{\psi, \cs})$ and for each $\kappa\in M(Y,\cs|H)$, we have that $\Lambda\circ \Omega^{-1}(\kappa)
=\mu\otimes\kappa$.
This yields (\ref{eq:cat}).

Fix $\kappa\in M^e(Y,\mathcal{S}|H)$, and let
$\kappa'\in M^e(Y,\mathcal{S}|H)$ be arbitrary.
For $\eta\in\{\kappa,\kappa'\}$, put
\[
    \mathcal O_\eta
    :=\{\eta\circ(gH):g\in G\}.
\]
Since $G/H$ is compact and its action on $M(Y,\mathcal{S}|H)$ is
continuous, $\mathcal O_\eta$ is compact. Moreover, all
measures in $\mathcal O_\eta$ are $H$-ergodic, because
$H$ is central in $G$.
Let $\mathsf P_\eta$ be the image of $\lambda_{G/H}$
under the orbit map
\[
    G/H\ni gH
    \longmapsto
    \eta\circ(gH)\in M(Y),
\]
where $M(Y)$ denotes the space of Borel probability
measures on $Y$. Averaging over $G/H$ gives a
$G$-invariant measure. Hence, by the unique ergodicity
of $\mathcal{S}$,
\[
    \int_{M(Y)}\theta\,d\mathsf P_\eta(\theta)
    =
    \int_{G/H}
        \eta\circ(gH)\,d\lambda_{G/H}(gH)
    =
    \nu.
\]
Thus $\mathsf P_\eta$ is the $H$-ergodic decomposition
measure of $\nu$. By uniqueness of ergodic decomposition,
\[
    \mathsf P_\kappa=\mathsf P_{\kappa'}.
\]
The compact sets $\mathcal O_\kappa$ and
$\mathcal O_{\kappa'}$ both have full measure for this
common probability measure, so they intersect.
Since intersecting orbits coincide, we obtain
$\kappa'\in\mathcal O_\kappa$.
As $\kappa'$ was arbitrary, it follows that
\[
    M^e(Y,\mathcal{S}|H)
    =
    \mathcal O_\kappa
    =
    \{\kappa\circ z:z\in G_\kappa\backslash G\}.
\]


We note that  the dynamical systems $(Y, \kappa\circ z, \cs|H)$, $z\in G_\kappa\backslash G$ are pairwise isomorphic.
Indeed, for each $g\in G$, the transformation $S_g$ conjugates $(Y, \kappa, \cs|H)$ with $(Y, \kappa\circ (G_\kappa g), \cs|H)$.
This implies, in turn, that the systems
$(X\times Y, T_{\psi, \cs}, \mu\otimes \kappa)$ and
$(X\times Y, T_{\psi, \cs}, \mu\otimes \kappa\circ z)$ are isomorphic for each
$z\in G_\kappa\backslash G$.
\end{proof}

In particular, if $Y=G$,  $G$ is compact Abelian, $S$ is the $G$-action on itself by rotations and $\phi$ is arbitrary then $T_{\phi,S}$
is an  Anzai skew product.

\subsection{Non-enclosed extensions and Cartesian products of enclosed-automor\-phisms}

     The enclosedness property is a generalization of the {\it countability of the set of ergodic components}.
However, despite the fact that  a finite extension of an automorphism with countably many ergodic components still has countably many ergodic components and, hence, is enclosed,
a finite extension of an {\it arbitrary} enclosed automorphism need not be enclosed as the following example shows.

\begin{Example}\label{e:22}
Let $T$ be an ergodic discrete spectrum automorphism on $(X,\mu)$.
Assume that for each $\omega\in\Omega:=\{0,1\}^\Bbb N$, there is a cocycle
$\phi_\omega$ for $T$ with values in $\Bbb Z/2\Bbb Z$ such that:

\begin{enumerate}
\item[---]
the mapping $\Omega\times X\ni(\omega,x)\mapsto\phi_\omega(x)$ is measurable,
\item[---]
the cocycle $\phi_\omega$ is ergodic for each $\omega$,
\item[---]
the skew product extensions $T_{\phi_\omega}$
and  $T_{\phi_{\omega'}}$ are not isomorphic if the sequences $\omega$ and $\omega'$
are not tail equivalent.\footnote{For a concrete example of such a situation, see e.g.\ \cite[\S4]{Kw},   (Kakutani's examples).}
\end{enumerate}

Let $\lambda$ denote the Bernoulli measure $\{0.5,0.5\}^{\otimes\Bbb N}$ on $\Omega$.
Consider the dynamical system  $(\Omega\times X,\lambda\otimes\mu, \text{Id}\times T)$.
By definition, it is enclosed.
On the other hand, consider
the following 2-point extension $R$ of $\text{Id}\times T$ acting on $(\Omega\times X\times\Z/2\Z,\la\ot\mu\ot\la_2)$ (with $\lambda_2$ being the $(0.5,0.5)$-measure) of this system:
$$
R(\omega, x, k):=(\omega, Tx, k+\phi_\omega(x)).
$$

We claim that $R$ is not enclosed. Indeed, the space of ergodic
components of $R$ is $(\Omega,\lambda)$, and for each $\omega\in\Omega$
the ergodic component corresponding to $\omega$ is the skew product
$T_{\varphi_\omega}$.
Suppose, to the contrary, that $R$ is enclosed. Then, by
Proposition~\ref{p:inac}~(B), there exist a set $\Omega_0\subset\Omega$ of full
$\lambda$-measure and an ergodic automorphism $S$ on a standard
probability space $(Y,\nu)$ such that, for every $\omega\in\Omega_0$,
the system
\[
   (X\times \mathbb Z/2\mathbb Z,\,
     \mu\otimes\lambda_2,\,
     T_{\varphi_\omega})
\]
is a factor of $(Y,\nu,S)$.
Each tail-equivalence class in $\Omega=\{0,1\}^{\mathbb N}$ is
countable. Hence, since $\Omega_0$ has full measure, we can choose an
uncountable subset $E\subset\Omega_0$ such that any two distinct
$\omega,\omega'\in E$ are not tail equivalent. By assumption,
$T_{\varphi_\omega}$ and $T_{\varphi_{\omega'}}$ are then
non-isomorphic.
For each $\omega\in E$, let
\[
   \Phi_\omega:
   L^2(X\times\mathbb Z/2\mathbb Z,\mu\otimes\lambda_2)
   \longrightarrow L^2(Y,\nu)
\]
denote the isometric embedding induced by a factor map from $S$ onto
$T_{\varphi_\omega}$, and put
\[
   H_\omega:=
   \Phi_\omega\Big(
      L^2(X\times\mathbb Z/2\mathbb Z,\mu\otimes\lambda_2)
      \ominus L^2(X,\mu)
   \Big).
\]
Each $H_\omega$ is a non-zero closed subspace of $L^2(Y,\nu)$.
Now, let $\omega,\omega'\in E$, $\omega\neq\omega'$. The two factor
maps determine a joining
\[
   \rho_{\omega,\omega'}
   \in J(T_{\varphi_\omega},T_{\varphi_{\omega'}}).
\]
Since $T_{\varphi_\omega}$ and $T_{\varphi_{\omega'}}$ are not
isomorphic, Lemma~\ref{l:strongRD} below implies that this joining is relatively
independent in the fibre coordinates. Consequently,
\[
   H_\omega\perp H_{\omega'}.
\]
Thus $L^2(Y,\nu)$ contains an uncountable family of pairwise
orthogonal non-zero closed subspaces. This is impossible because
$L^2(Y,\nu)$ is separable. The contradiction proves that $R$ is not
enclosed.

\end{Example}

\begin{Lemma}\label{l:strongRD} Assume that $T\in{\rm Aut}\xbm$ is an ergodic automorphism with discrete spectrum and let $\phi,\psi \colon X\to\Z/2\Z$ be two ergodic cocycles. If $T_\phi$ and $T_\psi$ are not isomorphic then $T_\phi$ and $T_\psi$ are (strongly) relatively disjoint in the following sense: Let $\rho\in J(T_\phi,T_\psi)$. Then $\rho$ is the relatively independent extension of its restriction $\rho|_{X\times X}$:
$$
\rho=\widehat{\rho|_{X\times X}},
$$
that is, $\rho=\rho|_{X\times X}\otimes \la_2\otimes \la_2$.
Hence,
$\int F\ot G\,d\rho=0$ for all functions $F,G\in L^2(X\times \Z/2\Z,\mu\ot\la_2)\ominus L^2(X,\mu)$.\end{Lemma}

\begin{proof}
In view of \cite{Le-Me}, the fact that $T_\phi$ and $T_\psi$ are not isomorphic is equivalent to the ergodicity of
all cocycles
$$
X\ni x\mapsto (\phi(Wx),\psi(x))\in \Z/2\Z\times\Z/2\Z,\;W\in C(T),$$
that is, the measure $\mu\ot\la_{2}\ot\la_{2}$ is the only $T_{(\phi\circ W,\psi)}$-invariant measure projecting on $\mu$ (and it is ergodic).
The only ergodic self-joinings of $T$ are graph measures $\mu_W$ with $W\in C(T)$:
$$
\mu_W(A\times B):=\mu(A\cap WB) \quad \text{for all Borel subsets $A,B\subset X$.}
$$
It follows that if $\rho\in J^e(T_\phi,T_\psi)$ then there is $W\in C(T)$ such that
$$
\rho=\mu_W\otimes\la_{2}\otimes\la_{2}.
$$
Therefore, disintegrating an arbitrary joining $\rho\in J(T_\phi,T_\psi)$ into ergodic components, we obtain
that
\begin{align*}
\rho&=\int_{C(T)}\mu_W\otimes\la_{2}\otimes\la_{2}\,d\PP(W)\\
&=
\left(\int_{C(T)}\mu_W\,d\PP(W)\right)\otimes\la_{2}\otimes\la_{2}\\
&=\rho|_{X\times X}\otimes\la_{2}\otimes\la_{2}\\
&=\widehat{\rho|_{X\times X}},
\end{align*}
as desired.
\end{proof}

\begin{Remark}\label{r:CarPro} If $T$ is enclosed, then the Cartesian square of $T$ need not be enclosed.
Indeed, let $X=\Bbb T^2$, $\mu$ be the Haar measure on $X$ and $z$ be an aperiodic element of $\Bbb T$.
We define two  transformations $T$ and $S$ on $(X,\mu)$ by setting
$$
T(x,y):=(zx, yx),\quad S(x,y):=(x,yx)
$$
for all $(x,y)\in\Bbb T^2$.
It is straightforward to verify that  the mapping
$$
(x_1,y_1,x_2,y_2)\mapsto (x_2x_1^{-1},y_2y_1^{-1})
$$
establishes a factor map between $(X\times X,\mu\otimes\mu,T\times T)$ and
$(X,\mu,S)$.
According to Proposition~\ref{p:inac}(A),
 if $T\times T$ were enclosed, then so would be $S$.

 However, the latter  is impossible in view of Example~\ref{ex:triv}(ii) as
 every set of full measure of ergodic components of $S$ contains an uncountable family of pairwise disjoint components.
 \end{Remark}

\subsection{Around  Markov enclosedness.  Proof of Proposition~\ref{p:jjm}}\label{s:tralala}
First notice that we could still generalize the notion of Markov enclosedness, say to
{\em piecewise Markov enclosedness}, by requiring the existence of a family of ergodic automorphisms $\{S_i\colon i\in I\}$ and joinings $\rho_i\in J(S_i\times \text{Id}_{[0,1]},T)$, $i\in I$, such that
$$
L^2(X,\mu)\ominus L^2({\rm Inv}_\mu)\subset\ov{\rm span}\bigg(\bigcup_{i\in I}{{\rm Im}(\Phi_{\rho_i})}\bigg).$$
However, it is not hard to see that each piecewise Markov enclosed automorphism $T$ is in fact Markov enclosed. Indeed,
first, using separability, note that the RHS space is generated by the images of a countable family $\Phi_{\rho_{i_k}}$, $k\geq1$.
Let $R_k:=S_{i_k}\times{\rm Id}_{[0,1]}$ act on the space $(Z_k,\mathcal{D}_k,\kappa_k)$.
Then, we consider $Z_0:=\bigsqcup_{k\geq 1}Z_k$ with the measure $\kappa_0=\sum_{k\geq1}a_k\kappa_k$ (with all $a_k>0$, $\sum_{i\geq1}a_i=1$) and the  corresponding automorphism $R_0$ acting on each $Z_k$ as $R_k$. It is not hard to see that $\rho:=\sum_{k\geq1}a_{k}\rho_{i_k} $ is a joining of $R_0$ with $T$ and
$$
\Phi_\rho (f)=\sum_{k\geq1}a_k\Phi_{\rho_{i_k}}(f_k),$$
where $f_k=f|_{Z_k}$ for $f\in L^2(Z_0,\kappa_0)$.
It is not hard to see that the automorphism $R_0$ is enclosed as, up to isomorphism, it has only countably many ergodic components. Therefore, $R_0$ is a factor of $S\times {\rm Id}_{[0,1]}$, with $S$ ergodic. Hence, we have the natural Markov operator $\Psi$ (the relevant orthogonal projection) from $L^2$-space of $S\times {\rm Id}_{[0,1]}$ onto $L^2(Z_0,\kappa_0)$ and finally  the Markov operator $\Phi_\rho\circ \Psi$ does the job.

In order to prove Proposition~\ref{p:jjm}, we first prove \eqref{Mproperty} for automorphisms whose a.a.\ ergodic components are isomorphic.
For this purpose,
we  observe that
thanks to  Proposition~\ref{c:jon17}, we can assume without loss of generality that
there exists a standard probability space $(\baX,\ov{\cb},\bamu)$ such that
$T=\text{Id}_{\baX}\times R$, where $R\in\,$Erg.
Then \eqref{Mproperty} follows straightforwardly from the following result which has been already obtained in \cite[Proposition~4.4]{Go-Le-Ru}  but we give here a different proof.

\begin{Prop}\label{p:iderg}
Let $R$ be an ergodic automorphism on $\zdk$ and let $(\baX,\ov{\cb},\bamu)$ be another probability space. Then
$$
\ov{\rm span}\Bigg(\bigcup_{\rho\in J(R',{\rm Id}_{\baX}\times R), R'\in {\rm Erg}}{\rm Im}(\Phi_\rho)\Bigg)\ominus \C 1=L^2({\rm Inv}_{\bamu\otimes\kappa})^\perp.$$
\end{Prop}
\begin{proof}
 Given a measurable function $N \colon \baX\to\Z$, consider the operator
 $$
 \Phi_N \colon L^2(Z,\kappa)\to L^2(\baX\times Z,\bamu\ot\kappa),
 $$
$$
\Phi_N(f)(\bax,z):=f(R^{N(\bax)}z).$$
Then, clearly, $\Phi_N(1)=1$ and $\Phi_N(f)\geq0$ if $f\geq0$.
Moreover,
\begin{multline*}
\langle \Phi_N^\ast1,f\rangle=\langle 1,\Phi_N(f)\rangle=\int \Phi_N(f)\,d\bamu \,d\kappa\\=
\int\Big(\int f(R^{N(\bax)}z)\,d\kappa(z)\Big)\,d\bamu(\bax)=
\int\Big(\int f(z)\,d\kappa(z)\Big)\,d\bamu(\bax)=\int f\,d\kappa,
\end{multline*}
so $\Phi_N^\ast(1)=1$.
Furthermore,
\begin{multline*}
\Phi_N\circ U_R(f)=\Phi_N(U_Rf)=(U_Rf)(R^{N(\bax)}z)\\=
(f\circ R)(R^{N(\bax)}z)
=
f(R^{N(\bax)+1}z)
\end{multline*}
and
\begin{multline*}
U_{{\rm Id}\times R}\circ \Phi_N(f)=U_{{\rm Id}\times R}(\Phi_N f)=\Phi_Nf({\rm Id}\times R(\bax,z))
\\=
\Phi_Nf(\bax,Rz)=f(R^{N(\bax)}(Rz)),
\end{multline*}
so   $\Phi_N\circ U_R=U_{{\rm Id}\times R}\circ \Phi_N$.

Now, take any measurable $A\subset \baX$ and let $f\in L^2(Z,\kappa)$. Consider $N \colon \baX\to\Z$ being the zero function and $N' \colon \baX\to\Z$ being the characteristic function of $A$. Then
$$
\Phi_N(f)-\Phi_{N'}(f)=1_A\otimes (f-f\circ R).$$
Now, the coboundaries of the form $h=f-f\circ R$, $f\in L^2(Z,\kappa)$, are dense in the space $L^2_0(Z,\kappa)$ (by the von Neumann theorem). Since $A\subset \baX$ is arbitrary, also $g\otimes h$
are in the closed span of ergodic Markov quasi-images, and the result follows (use also Remark~\ref{r:obraz}).
\end{proof}


\begin{proof}[Proof of Proposition~\ref{p:jjm}] (i)$\Rightarrow$(ii) Let $T$ act on $\xbm$ and be Markov enclosed.
By Proposition~\ref{p:iderg}, it follows that  each automorphism ${\rm Id}_Y\times E$ acting on $(Y\times Y_1,\mathcal{C}\otimes\mathcal{C}_1,\nu\otimes\nu_1)$ with $E$ ergodic satisfies~\eqref{Mproperty}.

Now, for some ergodic $E$ and some
$\rho\in J(\operatorname{Id}_Y\times E,T)$,
Markov enclosedness yields
$L^2(\operatorname{Inv}_\mu)^\perp
   \subset \overline{\operatorname{Im}\Phi_\rho}$.
In fact,
$$
   \operatorname{Im}\Phi_\rho
   \cap L^2(\operatorname{Inv}_\mu)^\perp
$$
is dense in $L^2(\operatorname{Inv}_\mu)^\perp$. Indeed, the Markov
operator $\Phi_\rho$ maps invariant functions to invariant functions
and maps the orthogonal complement of the invariant functions into
the corresponding orthogonal complement. Therefore, projecting an
approximation from $\operatorname{Im}\Phi_\rho$ onto
$L^2(\operatorname{Inv}_\mu)^\perp$ gives an approximation by elements
of
\[
   \operatorname{Im}\Phi_\rho
   \cap L^2(\operatorname{Inv}_\mu)^\perp.
\]
Hence, to conclude, it suffices to observe that for each
$\rho\in J(\operatorname{Id}_Y\times E,T)$,
\[
\overline{\operatorname{span}}
\left(
 \bigcup_{\substack{\lambda\in J(R',
             \operatorname{Id}_Y\times E)\\ R'\in\mathrm{Erg}}}
 \operatorname{Im}(\Phi_\rho\circ\Phi_\lambda)
\right)
\supset
\operatorname{Im}\Phi_\rho
\cap L^2(\operatorname{Inv}_\mu)^\perp .
\]


(ii)$\Rightarrow$(i) If \eqref{Mproperty} is satisfied, then the more the space $L^2({\rm Inv}_\mu)^\perp$ is covered by the   Markov quasi-images of automorphisms of the form $R\times {\rm Id}_{[0,1]}$, with $R$ ergodic. In other words, $T$ would be piecewise Markov enclosed. But we have already noticed that this property implies Markov enclosedness.

(i)$\Rightarrow$(iii)
Fix $S$ acting on $\ycn$ and $\rho$ satisfying \eqref{eq:defME}. Let
$\pi:(X,\cb,\mu)\to(\Gamma,\mathcal G,P)$ realize the
factor of invariant sets for $T$, so that $\pi_*\mu=P$, $\pi\circ T=\pi$ and
$\pi^{-1}\mathcal G={\rm Inv}_\mu$. We now adjoin $\pi(x)$ to the identity
coordinate $u\in[0,1]$, i.e., we put $D=[0,1]\times\Gamma$,
$\mathcal A=\cb([0,1])\otimes\mathcal G$, and define the probability
$\lambda$ on $D$ by
$$
       \lambda(A\times C)=\rho(A\times Y\times\pi^{-1}C)
       \qquad(A\in\cb([0,1]),\ C\in\mathcal G).
$$
Our enlarged source system is now
$
 (D\times Y,\ \mathcal A\otimes\mathcal C,\ \lambda\otimes\nu,\
       {\rm Id}_D\times S)$.
Let $$j:[0,1]\times Y\times X\to (D\times Y)\times X,\;\;j(u,y,x)=((u,\pi(x)),y,x).$$
On $(D\times Y)\times X$ consider the measure
$\widetilde\rho=j_*\rho$.
It is invariant under $({\rm Id}_D\times S)\times T$ because
\(\pi\circ T=\pi\). Its $X$-marginal is $\mu$. Its marginal on
$D\times Y$ is a joining of $(D,\lambda,{\rm Id}_D)$ and $(Y,\nu,S)$.
By the disjointness of the identity and an ergodic automorphism, this
marginal is $\lambda\otimes\nu$. Thus,
$\widetilde\rho\in J({\rm Id}_D\times S,T)$.

Since $$
\widetilde\rho|_{[0,1]\times Y\times X}=\rho, \;\;\widetilde{\rho}|_{\Gamma\times X}=\Delta_{\pi}$$
(where $\Phi_{\Delta_\pi}(b)=b\circ \pi$), we have   ${\rm Im}(\Phi_{\widetilde\rho})\supset {\rm Im}(\Phi_\rho)\cup L^2({\rm Inv}_\mu)$, and therefore, $\Phi_{\widetilde\rho}$ has dense image in $L^2(X,\mu)$.

Finally, the standard probability space $(D,\mathcal A,\lambda)$
is atomless since its first marginal is ${\rm Leb}$. Choose a measure-space
isomorphism
$$
\theta:(D,\lambda)\to([0,1],{\rm Leb})
$$
 modulo null sets and set
$\rho'=(\theta\times{\rm Id}_Y\times{\rm Id}_X)_*\widetilde\rho$.
The change of identity coordinate preserves the operator range, since
$$
\Phi_{\rho'}h=
\Phi_{\widetilde\rho}(h\circ(\theta\times{\rm Id}_Y))
$$
and pullback by \(\theta\times{\rm Id}_Y\) is unitary. This gives the required
joining on the original source.

(iii)$\Rightarrow$(ii) is obvious.
\end{proof}

\subsection{Some properties of the d-bar distance}\label{s:dbar}

Let $(K,d)$ be a nonempty compact metric space, $\# K>1$, and let $S$ be the leftward shift on $K^\bbZ$.
The space $M(K^\bbZ,S)$ admits a generalization of Ornstein's ``$d$-bar'' metric:
$$
\ol{d}(\nu,\nu') := \inf\bigg\{\int d(y_0,y'_0)\ d\lambda(y,y')
\colon  \la\ \hbox{is a joining of}\ \nu\ \hbox{and}\ \nu'\bigg\},
$$
where $\nu,\nu' \in M(K^\bbZ,S)$ and $y=(y_n)_{n\in\Bbb Z}, \ y'=(y_n')_{n\in\Bbb Z}\in K^\Bbb Z$.
By the $*$-weak compactness of the set of joinings $J(\nu,\nu')=J((S,\nu), (S,\nu'))$, this infimum is always attained.
We note that $\ol{d}$ generates a topology on $M(K^\bbZ,S)$ which is  neither compact nor separable.
  Although $\ol{d}$ is strictly stronger than the weak topology, the following holds.

\begin{Lemma}\label{lem:lsc} The mapping $M(K^\bbZ,S)\times M(K^\bbZ,S)
\ni (\nu,\nu')\mapsto \ol{d}(\nu,\nu')$ is $*$-weak lower semicontinuous.
\end{Lemma}

Of course,  this claim is folklore  but we were unable to find an exact reference to it.
Therefore, we provide a  proof.

\begin{proof}
We have to show that for each $a>0$, the set
$$
\{(\nu,\nu')\in M(K^\bbZ,S)^2\colon \ol{d}(\nu,\nu')\le a \}
$$
is $*$-weak closed.
Let a sequence $(\nu_n,\nu_n')$, $n\in\Bbb N$, $*$-weakly converge to $(\nu,\nu')$ and $\ol{d}(\nu_n,\nu_n')\le a$ for all $n$.
Pick a subsequence $(n_k)_{k=1}^\infty$
such that
$$
\ol{d}(\nu_{n_k},\nu_{n_k}')=\liminf_{n\in\Bbb N}\ol{d}(\nu_n,\nu_n').
$$
For each $k$, choose a joining $\rho_k\in J(\nu_{n_k},\nu'_{n_k})$ such that
$$
\ol{d}(\nu_{n_k},\nu_{n_k}')=\int\ol{d}(y_0,y_0')\,d\rho_k(y,y').
$$
Since $M(K^\bbZ\times K^{\bbZ},S\times S)$ is weak-$\ast$ compact, we can assume without loss of generality (passing to a further subsequence, if necessary) that
the sequence $(\rho_k)_{k\in\Bbb N}$ converges to some  measure
$\rho\in M(K^\bbZ\times K^{\bbZ},S\times S)$.
Let $\widetilde\nu$ and $\widetilde\nu'$ denote the left and the right marginal projections of $\rho$.
Since the two  projections are continuous as mappings from $M(K^\bbZ,S)^2$ to $M(K^\bbZ,S)$, it follows that
$\nu_{n_k}\to\widetilde\nu$ and $\nu_{n_k}'\to\widetilde\nu'$.
Hence, $\nu=\widetilde\nu$ and $\nu'=\widetilde\nu'$.
Thus, $\rho\in J(\nu,\nu')$.
We now have
$$
\ol{d}(\nu,\nu')\le
\int\ol{d}(y_0,y_0')\,d\rho(y,y')=\lim_{k\to\infty}\int\ol{d}(y_0,y_0')\,d\rho_k(y,y')
=\lim_{k\to\infty}\ol{d}(\nu_{n_k},\nu_{n_k}').
$$
Hence, $\ol{d}(\nu,\nu')\le a$, as desired.
\end{proof}

We  will also show that the $d$-bar topology is ``compatible'' with the inverse limit operation for the underlying  compact metric spaces.

Given $n\in\Bbb N$, let $(K_n,d_n)$ be a compact metric space. After multiplying each $d_n$ by a positive constant, which does not change the corresponding $\ov{d}_n$-topology. we may and will assume that
$$
{\rm diam}(K_n,d_n)\leq1\text{ for every }n\geq1.$$
Let $p_n \colon K_{n+1}\to K_n$ be a continuous onto mapping.
Denote by $K$ the inverse limit of the sequence
$$
K_1 \overset{p_1}\longleftarrow K_2\overset{p_2}\longleftarrow\cdots
$$
Then $K$ is a compact metric space.
Denote by $q_n \colon K\to K_n$ the canonical projections.
The topology of $K$ is compatible with the metric
$$
d(k,k'):=\sum_{n=1}^\infty\frac1{2^n}d_n(q_n(k),q_n(k'))
$$
 for all  $k,
k'\in K$.
Denote by $S_n$ the leftward shift on $K_n^\Bbb Z$.
Consider an associated sequence of topological dynamical systems
$$
(K_1^\Bbb Z ,S_1)\overset{p_1^\Bbb Z}\longleftarrow (K_2^\Bbb Z,S_2)\overset{p_2^\Bbb Z}\longleftarrow\cdots,
$$
where the mappings $p_n^\Bbb Z$ are equivariant, i.e. $S_np_n^\Bbb Z=p_n^\Bbb ZS_{n+1}$
for all $n\in\Bbb N$.
Then the inverse limit of this sequence is the system $(K^\Bbb Z,S)$, where $S$ is the leftward shift.
Then $q_n^\Bbb Z$ is the canonical equivariant projection of $(K^\Bbb Z,S)$ onto $(K_n^\Bbb Z,S_n)$.

\begin{Lemma}\label{le:projdbar} The topology generated by the $\ol{d}$-distance on $M(K^\Bbb Z,S)$
is the inverse limit of the topologies generated by the $\ol{d_n}$-distance on
$M(K_n^\Bbb Z,S_n)$ as $n\to\infty$.
\end{Lemma}
\begin{proof}
First of all, for each $n$, we replace  $d_n$ with another metric $r_n$ compatible with the same topology on $K_n$:
$$
r_n(k,k'):=\sum_{j=1}^n\frac 1{2^j}d_j\big(p_j\circ\cdots \circ p_{n-1}(k),p_j\circ\cdots\circ p_{n-1}(k')\big ).
$$
If $j=n$ in this sum then by $p_{n}\circ p_{n-1}$ (which has no sense, of course), we mean the identity.
Then the topology generated by the $\ol{r_n}$-distance is the same as the topology generated by the $\ol{d_n}$-distance.
(Indeed, as ${\rm id}:(K_n,d_n)\to (K_n,r_n)$ is uniformly continuous, for $\vep>0$ we can find $\delta>0$ such that $d_n(x,y)<\delta$ implies $r_n(x,y)<\vep/2$. Take any $\la\in J(\mu,\nu)$, then setting $M={\rm diam}(K_n,r_n)$, we obtain
$$
\int r\,d\la\leq \vep/2+M\la\{[d(x_0,y_0)\geq \delta]\}\leq \vep/2+ \frac M\delta\int d\, d\la$$
by Markov inequality. Choose $\la$ realizing $\ov{d}_n(\mu,\nu)$ to obtain $\ov{r}_n(\mu,\nu)\leq \vep/2+\frac M\delta \ov{d}_n(\mu,\nu)$, so for $\ov{d}_n(\mu,\nu)<\frac{\vep\delta}{2M}$, we obtain $\ov{r_n}(\mu,\nu)<\vep$.)

Now, take two measures
$\nu,\nu'\in M(K^\Bbb Z,S)$.
Then
$$
\ol{d}(\nu,\nu')=\inf_{\rho\in J(\nu,\nu')}\int_{K^\Bbb Z\times K^\Bbb Z}\sum_{n=1}^\infty\frac1{2^n}d_n(q_n(k_0),q_n(k_0'))\,d\rho(k,k').
$$
Since for every $N>0$,
$$
\sum_{n=1}^N\frac1{2^n}d_n(q_n(k_0),q_n(k_0'))=r_N(q_N(k_0), q_N(k_0')),
$$
it follows that
$$
\ol{d}(\nu,\nu')-\frac1{2^N}
\le \inf_{\rho\in J(\nu,\nu')}\int_{K^\Bbb Z\times K^\Bbb Z}r_N(q_N(k_0), q_N(k_0'))d\rho(k,k')\le \ol{d}(\nu,\nu').
$$
Let $\nu_N$ and $\nu_N'$ be the pushforwards of $\nu$ and $\nu'$ respectively onto $K_N^\Bbb Z$.
Then  $(q_N^{\Bbb Z}\times q_N^{\Bbb Z})_*(J(\nu,\nu'))=
J(\nu_N,\nu_N')$.
Therefore,
$$
\inf_{\rho\in J(\nu,\nu')}\int_{K^\Bbb Z\times K^\Bbb Z}r_N(q_N(k_0), q_N(k_0'))d\rho(k,k')=\ol{r_N}(\nu_N,\nu_N').
$$
Thus, we obtain that
$$
\ol{d}(\nu,\nu')-\frac1{2^N}
\le \ol{r_N}(\nu_N,\nu_N')\le \ol{d}(\nu,\nu').
$$
It follows that the topology generated by the $\ol{d}$-distance
coincides with the inverse limit of the $\ol{r_N}$-topologies as $N\to\infty$.
\end{proof}

\subsection{Enclosedness via the d-bar.  Proof of Theorem~\ref{theorem:f} and Theorem~\ref{t:Ture} }\label{subsect}

In this subsection we will use the $d$-bar distance  to show the enclosedness property for some classes of dynamical systems.
First, we  prove Theorem~\ref{theorem:f}.

\begin{proof}[Proof of Theorem~\ref{theorem:f}]
In view of Proposition~\ref{p:inac}(B),
it remains to prove only the hard part
(iii)$\Rightarrow$(ii).
By Lem\-ma~\ref{lem:sep}, the set of factors of $(Y,\kappa,S)$ is $\widebar d$-separable.
(It is not assumed in that lemma that $S$ is ergodic.)
Hence the set of ergodic components $(T,\nu_\gamma)$, $\gamma\in\Gamma$, is $\widebar d$-separable (upon deleting a subset of zero measure, if necessary).
On the other hand, each $\widebar d$-separable subset of ergodic dynamical systems has a common
ergodic extension by Proposition~\ref{prop:sep}.
\end{proof}

Next, we will give a characterization of topological enclosedness via the $d$-bar.
For that we will need a topological lemma.

\begin{Lemma}\label{graphs}
Let $(K,r)$ be a Polish space and let  $A$ be a symmetric $G_\delta$ subset in $K\times K$.
If there is an uncountable subset $R\subset K$ such that $(R\times R)\setminus\{(k,k')\in K\times K\colon k= k'\}\subset A$ then there is a perfect subset
$P\subset K$ such that
$(P\times P)\setminus\{(k,k')\in K\times K\colon k=k'\}\subset A$.
\end{Lemma}
\begin{proof} Let $r$ be a complete and bounded metric on $K$ compatible with the topology.
Since $A$ is a symmetric $G_\delta$, there exists a sequence $(U_n)_{n=1}^\infty$
of symmetric open subsets of $K\times K$ such that $U_1\supset U_2\supset\cdots$
and $\bigcap_{n=1}^\infty U_n=A$.
Denote by $\mathcal L$ the set of all finite words over $\{0,1\}$, i.e.\
$\mathcal L=\bigsqcup_{n=0}^\infty\{0,1\}^n$.
For  a word  $w\in\mathcal L$, let $l(w)$ denote the length of $w$.
We intend to construct for each $w\in\mathcal L$,
a nonempty open set $V_w\subset K$
 such that the following are satisfied:
 \begin{itemize}
 \item[(i)]
 $\widebar{V_{wi}}\subset V_w$ for all $w\in \mathcal L$ and  $i=0,1$,
 \item[(ii)]
  $\widebar{V_{w0}}\cap  \widebar{V_{w1}}=\emptyset$ for all $w\in \mathcal L$,
  \item[(iii)]
  diam\,$V_w<2^{-l(w)}$ for all $w\in \mathcal L$,
  \item[(iv)]
  $V_w\cap R$ is uncountable,
  \item[(v)]
  if $w,w'\in\{0,1\}^n$ and $w\ne w'$ then $\widebar{V_{w}}\times\widebar{V_{w'}}\subset U_n$ for all $n$.
 \end{itemize}
 The construction will be done recursively.
 On the first step, we let $V_{\emptyset}:=K$.
 Assume that we have defined $V_w$ for all $w\in\mathcal L$ with $l(w)\le n$.
 For each such $w$, since  the set $V_w\cap R$ is uncountable,
it contains two different condensation points.
Choose them and call them $x_{w0}$ and $x_{w1}$.
Now, take arbitrary $z,z'\in\{0,1\}^{n+1}$ with $z\ne z'$.
Then $x_z\ne x_{z'}$ and both belong to $R$.
Hence
$$
(x_z,x_{z'})\in (R\times R)\setminus\{(k,k)\colon k\in K\}\subset A\subset U_{n+1}.
$$
Since
$U_{n+1}$ is open,
there are neighbourhoods of $x_z$ and $x_{z'}$ whose Cartesian product lies in $U_{n+1}$.
Since there are only finitely many of such pairs $x_z\ne x_{z'}$, we can shrink these neighbourhoods so to obtain
open subsets $V_{w}\ni x_w$ satisfying (i)--(v) for all words $w$
with $l(w)=n+1$.
\newline\indent
Now, let
$$
P:=\bigcap_{n=1}^\infty\bigcup_{l(w)=n}\widebar{V_{w}}.
$$
Then $P$ is a closed subset of $K$.
Moreover, given $w=(i_n)_{n=1}^\infty\in\{0,1\}^\Bbb N$, the intersection
$\bigcap_{n=1}^\infty \widebar{V_{(i_1\dots i_n)}}$ is a singleton.
Denote it by $\vartheta(w)$.
It is a routine to verify that
the mapping
$$
\{0,1\}^\Bbb N\ni w \mapsto \vartheta(w)\in P
$$
is a homeomorphism.
Hence $P$ is  perfect.
If two sequences $w=(i_m)_{m=1}^\infty$ and $w'=(i_m')_{m=1}^\infty$ in $\{0,1\}^\Bbb N$ are different then there is $N>0$ such that $w_n:=(i_1,\dots,i_n)\ne
(i_1',\dots,i_n')=:w_n'$ for all $n>N$.
By (v),
$
\widebar{V_{w_n}}\times\widebar{V_{w_n'}}\subset U_n.
$
Hence,
$$
(\vartheta(w),\vartheta(w'))=\bigcap_{n=N+1}^\infty(\widebar{V_{w_n}}\times\widebar{V_{w_n'}})\subset \bigcap_{n=N+1}^\infty U_n=A.
$$
Therefore,
$(P\times P)\setminus\{(k,k')\in K\times K\colon k=k'\}\subset A$, as desired.
\end{proof}

Let $X$ be a compact metric space and let $T$ be a homeomorphism of $X$.
Take another compact metric space $K$ and a continuous one-to-one mapping $\pi \colon X\to K$.
Denote by $\pi^\Bbb Z$ the equivariant mapping
$$
X\ni x\mapsto \pi^\Bbb Z(x):=(\pi(T^nx))_{n\in\Bbb Z}\in K^\Bbb Z.
$$
Let $\pi^\Bbb Z_*$ stand for the associated mapping from $M(X,T)$ to
$M(K^\Bbb Z,S)$.
Of course,
\begin{enumerate}
\item[---]
$\pi^\Bbb Z_*(M(X,T))$ is a closed convex subset of $M(K^\Bbb Z,S)$ and
\item[---]
$\pi^\Bbb Z_*$ is an affine homeomorphism of $M(X,T)$ onto
$\pi^\Bbb Z_*(M(X,T))$.
\end{enumerate}

\begin{Prop}\label{pr:my} Assume that $\pi^\Bbb Z_*(M^e(X,T))$ is not  $\ol{d}$-separable.
Then there is a nonatomic probability Borel measure $\kappa$ on
$\pi^\Bbb Z_*(M^e(X,T))$ such that each $*$-weak Borel subset of
$\pi^\Bbb Z_*(M^e(X,T))$ of full measure $\kappa$
is  not  $\ol{d}$-separable.
\end{Prop}

\begin{proof} Let $\delta>0$.
It follows from  Zorn's lemma that there is a maximal subset $P_\delta\subset \pi^\Bbb Z_*(M^e(X,T))$
such that $\ol{d}(\nu,\nu')\ge\delta$ for all $\nu\ne\nu'\in P_\delta$.
We claim that there is $\delta_0>0$ such that
$P_{\delta_0}$ is uncountable.
Indeed, otherwise, for each $n>0$, the set
$P_{1/n}$ would be countable.
Hence, the union $\bigcup_nP_{1/n}$ is also countable.
However, it is straightforward to check that $\bigcup_nP_{1/n}$ is dense in
$\pi^\Bbb Z_*(M^e(X,T))$.
Hence, $\pi^\Bbb Z_*(M^e(X,T))$
is $\ol{d}$-separable, a contradiction.

It follows from Lemma~\ref{lem:lsc} that the set
$\{(\nu,\nu')\in M(K^\Bbb Z,S)^2\colon \ol{d}(\nu,\nu')> \delta\}$ is $*$-weakly open in $M(K^\Bbb Z,S)^{\times 2}$ for each $\delta>0$.
Hence, the set
$$
A(\delta_0):=\{(\nu,\nu')\in \pi^\Bbb Z_*(M^e(X,T))^{\times 2}\colon \ol{d}(\nu,\nu')\ge \delta_0\}
$$
 is a $G_\delta$ in  $\pi^\Bbb Z_*(M^e(X,T))^{\times 2}$.
 Of course, $A(\delta_0)\supset P_{\delta_0}^{\times 2}\setminus\{(\nu,\nu)\colon \nu\in P_{\delta_0}\}$.
 By Lemma~\ref{graphs}, there exists a $*$-weak perfect subset $J\subset \pi_*^\Bbb Z(M^e(X,T))$
 such that
 $$
 (J\times J)\setminus\{(\nu,\nu)\colon \nu\in J\}\subset A(\delta_0).
 $$
 Thus, for all points $\nu,\nu'\in J$, if $\nu\ne\nu'$ then $\ol{d}(\nu,\nu')\ge\delta_0$.
 Fix a Borel non-atomic probability $\kappa$ on $J$.
 If $B$ is a Borel subset of $\pi_*^\Bbb Z(M^e(X,T))$ and $\kappa(B)=1$
 then $\kappa(B\cap J)=1$.
Since $\kappa$ is nonatomic,  $B\cap J$ is uncountable.
Hence, $B$ is not $\ol{d}$-separable.
\end{proof}

From Appendix  and Proposition~\ref{pr:my} we deduce the following characterization of the topological enclosedness
property for  topological systems.

\begin{Cor}\label{co:d-bar}
{\em The following are equivalent:
\begin{enumerate}
\item[(i)]
$\pi^\Bbb Z_*(M^e(X,T))$ is $\ol{d}$-separable.
\item[(ii)]
For each measure $\mu\in M(X,T)$, the dynamical system $(X,\mu,T)$ is enclosed.
\item[(iii)]
There exists a dynamical system $(Y,\kappa, R)$ such that $(X,\mu,T)$ is a factor of $(Y,\kappa, R)$
for each $\mu\in M^e(X,T)$.
\item[(iv)]
There exists an ergodic dynamical system $(Y,\kappa, R)$ such that $(X,\mu,T)$ is a factor of $(Y,\kappa, R)$
for each $\mu\in M^e(X,T)$.
\end{enumerate}}
\end{Cor}

\begin{proof} Proposition~\ref{prop:sep} gives the implication (i)$\Rightarrow$(iv).
The implication (iii)$\Rightarrow$(ii)  follows from the definition of URE (see Theorem~\ref{theorem:f}(iii)).
Of course, the implication (iv)$\Rightarrow$(iii) is trivial.
Finally, Proposition~\ref{pr:my} and Corollary~\ref{cor:Tim} yield the implication (ii)$\Rightarrow$(i).
Indeed,
suppose, to the contrary, that
$E:=\pi_*^{\mathbb Z}\bigl(M^e(X,T)\bigr)$
is not $\bar d$-separable. By Proposition~\ref{pr:my}, there exists a
nonatomic Borel probability measure $\kappa$ on $E$ such that no
Borel subset of $E$ of full $\kappa$-measure is $\bar d$-separable.
Consider the barycenter
\beq\label{e:ba}\nu:=\int_E \omega\,d\kappa(\omega).\eeq
Since $\pi_*^{\mathbb Z}(M(X,T))$ is a closed convex subset of
$M(K^{\mathbb Z},S)$, we have
$\nu\in\pi_*^{\mathbb Z}(M(X,T))$.
Hence there exists $\mu\in M(X,T)$ such that
$\pi_*^{\mathbb Z}\mu=\nu$.
By assumption (ii), the system $(X,\mu,T)$ is enclosed. Since
$\pi^{\mathbb Z}$ establishes a measure-theoretic isomorphism between
$(X,\mu,T)$ and $(K^{\mathbb Z},\nu,S)$ (up to restricting the latter
to the full-measure set $\pi^{\mathbb Z}(X)$), the shift system
$(K^{\mathbb Z},\nu,S)$ is enclosed as well.
Moreover, since $\kappa$ is concentrated on $E\subset P^e$ and \eqref{e:ba} holds,
the uniqueness of the ergodic decomposition implies that $\kappa$ is
precisely the ergodic decomposition measure $\theta_\nu$ of $\nu$.
By Corollary~\ref{cor:Tim}, there exists a $\bar d$-closed and
$\bar d$-separable set $F\subset P^e$ such that $\theta_\nu(F)=1$.
By Lemma~\ref{lem:Borel}, $F$ is Borel for the vague topology. Since
$\theta_\nu=\kappa$ and $\kappa(E)=1$, we obtain
$\kappa(F\cap E)=1$.
But $F\cap E$ is a Borel $\bar d$-separable subset of $E$, which
contradicts the defining property of $\kappa$ given by
Proposition~\ref{pr:my}. Therefore, $E$ is $\bar d$-separable.
\end{proof}

\begin{proof}[Proof of Theorem~\ref{t:Ture}] The result follows immediately from Corollary~\ref{co:d-bar}.\end{proof}


\subsection{Inverse limits of enclosed automorphisms. Proof of Proposition~\ref{t:inv}}
We will show that the inverse limit of arbitrary enclosed systems remains enclosed utilizing the $d$-bar metric.

\begin{proof}[Proof of Proposition~\ref{t:inv}]
Let
\begin{equation}\label{eq:inv}
(X_1,\mu_1,T_1)\longleftarrow (X_2,\mu_2,T_2)\longleftarrow\cdots
\end{equation}
 be an infinite inverse sequence of enclosed automorphisms.
Denote by $(X,\mu,T)$ the inverse limit of this system.


Without loss of generality we may assume that for each $n\in\Bbb N$, there exist
\begin{enumerate}
\item[---] a compact metric space
$(K_n,d_n)$,
\item[---]  a continuous onto mapping $p_n \colon K_{n+1}\to K_n$ and
\item[---] a probability measure $\nu_n$ on $K_n^\Bbb Z$
\end{enumerate}
such that  $\nu_n$ is invariant under the leftward shift $S_n$ on  $K_n^\Bbb Z$ and (\ref{eq:inv}) is isomorphic to the sequence
\begin{equation}\label{eq:new}
(K_1^\Bbb Z,S_1,\nu_1) \overset{p_1^\Bbb Z}\longleftarrow (K_2^\Bbb Z,S_2,\nu_2)\overset{p_2^\Bbb Z}\longleftarrow
\cdots,
\end{equation}
where $p_n^\Bbb Z(y):=(p_n(y_j))_{j\in\Bbb Z}$ for all $y=(y_j)_{j\in\Bbb Z}\in K_{n+1}^\Bbb Z$.
Let $K$ be the inverse limit of the sequence $K_1 \overset{p_1}\longleftarrow K_2\overset{p_2}\longleftarrow\cdots$.
Denote by $S$ the leftward shift  on  $K^\Bbb Z$.
Denote by $\nu$ the inverse limit of the sequence $(\nu_n)_{n=1}^\infty$.
Then $\nu$ is a Borel $S$-invariant probability on $K^\Bbb Z$ and
the dynamical system $(K^\Bbb Z,\nu, S)$ is the inverse limit of (\ref{eq:new}).
Then  $(p_n^\Bbb Z)_*$ is a continuous affine mapping from $M(K_{n+1}^\Bbb Z,S_{n+1})$ to
$M(K_{n}^\Bbb Z,S_{n})$ and  $(p_n^\Bbb Z)_*(\nu_{n+1})=\nu_n$ for each $n\in\Bbb N$.
Let $\kappa_n$ be the unique probability on $M^e(K_{n}^\Bbb Z,S_{n})$ such that $\nu_n=\int_{M^e(K_{n}^\Bbb Z,S_{n})}\tau\,d\kappa_n(\tau)$.
In other words, $\kappa_n$ can be interpreted as  {\it the ergodic decomposition}  of $\nu_n$.
Then $(p_n^\Bbb Z)_{**}(\kappa_{n+1})=\kappa_n$ for each $n\in\Bbb N$.
Thus, we obtain an inverse sequence of standard probability spaces
$$
(M^e(K_{1}^\Bbb Z,S_1),\kappa_1) \overset{(p_1^\Bbb Z)_*}\longleftarrow
(M^e(K_{n}^\Bbb Z,S_{2}) ,\kappa_2)\overset{(p_2^\Bbb Z)_*}\longleftarrow\cdots.
$$
The inverse limit of this sequence is exactly the space $(M^e(K^\Bbb Z,S),\kappa)$ such that
$\nu=\int_{M^e(K^\Bbb Z,S)}\tau\,d\kappa(\tau)$,
i.e.\ $\kappa$ is the ergodic decomposition of $\nu$.

By the enclosedness assumption and Corollary~\ref{cor:Tim}, for each
$n\in\mathbb N$ there exists a Borel $\bar d_n$-separable set
$E_n\subset M^e(K_n^{\mathbb Z},S_n)$
such that $\kappa_n(E_n)=1$. Set
$$E:=
   \left\{
      \tau\in M^e(K^{\mathbb Z},S):
      (q_n^{\mathbb Z})_*\tau\in E_n
      \text{ for every }n\ge1
   \right\}.$$
Then $E$ is Borel and $\kappa(E)=1$, since
$(q_n^{\mathbb Z})_{**}\kappa=\kappa_n
   \qquad\text{for every }n\ge1$.
By Lemma~\ref{le:projdbar}, the $\bar d$-topology on
$M(K^{\mathbb Z},S)$ is the inverse-limit topology of the
$\bar d_n$-topologies. Hence the map
$$
   \tau\longmapsto
   \bigl((q_n^{\mathbb Z})_*\tau\bigr)_{n\ge1}
$$
is a topological embedding, and its restriction to $E$ takes values in
the countable product
$\prod_{n\ge1}E_n$.
Since each $E_n$ is $\bar d_n$-separable, this product is separable.
It follows that $E$ is $\bar d$-separable. Since $\kappa(E)=1$,
Theorem~B implies that $(K^{\mathbb Z},\nu,S)$ is enclosed, and
therefore so is its isomorphic copy $(X,\mu,T)$.
\end{proof}

\subsection{Remarks on the inverse limits of enclosed automorphisms }

\begin{Remark}
By Proposition~\ref{t:inv}, the inverse limit of a sequence of enclosed automorphisms  remains enclosed.
Hence, the ergodic components of the inverse limit have a common extension.
However, Proposition~\ref{t:inv} does not
give any explicit description of the common extension.
We now provide such a description
in a particular case where each transformation in the sequence has countably many ergodic components.

Let $T_1\leftarrow T_2\leftarrow~\cdots$ be an
 inverse  sequence of probability preserving transformations
such  that each $T_n$ has at most countably many ergodic components.
Let a transformation $R$ be  the inverse limit of this sequence.

Denote by $(W_1,\kappa_1)$  the space of ergodic components
of $T_1$.
Then $W_1$ is countable.
Hence, we
 can consider $T_1$ as a disjoint union of ergodic transformations
$T_{1,w_1}$, $w_1\in W_1$:
$$
T_1=\bigsqcup_{w_1\in W_1}T_{1,w_1}.
$$
Let $(X_{1,w_1},\mu_{1,w_1})$ denote the space of $T_{1,w_1}$.
Consider an ergodic joining of the family
$T_{1,w_1}$, $w_1\in W_1$.
Denote it by $S_1$.
Then for each $w_1\in W_1$, there is a factor mapping $q_{1,w_1}$
that intertwines $S_1$ with
$T_{1,w_1}$.

Next, let $(W_2,\kappa_2)$ be the space of ergodic components
of $T_2$.
We can consider $T_2$ as a disjoint union of ergodic transformations
$T_{2,w_2}$, $w_2\in W_2$:
$$
T_2=\bigsqcup_{w_2\in W_2}T_{2,w_2}.
$$
Let
$(X_{2,w_2}, \mu_{2,w_2})$ denote the space of
$T_{2,w_2}$, $w_2\in W_2$.
Then the factor mapping $T_2\to T_1$ determines  a canonical projection
$\pi_{1} \colon (W_2,\kappa_2)\to (W_1,\kappa_1)$
and factor mappings
$$
r_{1,w_2} \colon (X_{2,w_2}, \mu_{2,w_2},T_{2,w_2})\to
(X_{1,\pi_1(w_2)}, \mu_{1,\pi_1(w_2)},T_{1,\pi_1(w_2)})
$$
for each $w_2\in W_2$.

We now construct an ergodic common extension $S_2$ of the family
$(T_{2,w_2})_{w_2\in W_2}$ in such a way that $S_2$ is also an
extension of $S_1$ and the corresponding factor maps are compatible
with the maps $r_{1,w_2}$.
Let $(Z_1,\eta_1,S_1)$ be the probability space on which $S_1$ acts.
For each $w_2\in W_2$, put $w_1:=\pi_1(w_2)$. We have two factor
maps onto the same ergodic system $T_{1,w_1}$:
$$
q_{1,w_1}: (Z_1,\eta_1,S_1)
      \longrightarrow
      (X_{1,w_1},\mu_{1,w_1},T_{1,w_1})
$$
and
$$
   r_{1,w_2}:
   (X_{2,w_2},\mu_{2,w_2},T_{2,w_2})
      \longrightarrow
   (X_{1,w_1},\mu_{1,w_1},T_{1,w_1}).
$$
We therefore form the relatively independent joining
$\lambda_{w_2}$ of $S_1$ and $T_{2,w_2}$ over their common factor
$T_{1,w_1}$. More explicitly, if
$$
   \eta_1
   =
   \int_{X_{1,w_1}}\eta_{1,z}\,d\mu_{1,w_1}(z)
$$
and
$$
   \mu_{2,w_2}
   =
   \int_{X_{1,w_1}}\mu_{2,w_2,z}\,d\mu_{1,w_1}(z)$$
are the disintegrations corresponding to $q_{1,w_1}$ and
$r_{1,w_2}$, respectively, then
$$
   \lambda_{w_2}
   :=
   \int_{X_{1,w_1}}
      \eta_{1,z}\otimes\mu_{2,w_2,z}\,
      d\mu_{1,w_1}(z).
$$
Thus $\lambda_{w_2}$ is a joining of $S_1$ and $T_{2,w_2}$ and it is
concentrated on the set
$$
   \left\{
      (z_1,x)\in Z_1\times X_{2,w_2}:
      q_{1,w_1}(z_1)=r_{1,w_2}(x)
   \right\}.
$$
Disintegrate $\lambda_{w_2}$ over its first marginal:
$$
   \lambda_{w_2}
   =
   \int_{Z_1}
      \delta_{z_1}\otimes\lambda_{w_2,z_1}\,
      d\eta_1(z_1).
$$
Since $W_2$ is countable, we can now take the relatively independent
product of the joinings $\lambda_{w_2}$ over their common
$S_1$-coordinate. Namely, define a probability measure $\Lambda$ on
$ Z_1\times\prod_{w_2\in W_2}X_{2,w_2}$
$$
   \Lambda
   :=
   \int_{Z_1}
      \delta_{z_1}\otimes
      \bigotimes_{w_2\in W_2}\lambda_{w_2,z_1}\,
      d\eta_1(z_1).
$$
This measure is invariant under
   $S_1\times\prod_{w_2\in W_2}T_{2,w_2}$.
Its marginal on $Z_1$ is $\eta_1$, and its marginal on every
$X_{2,w_2}$ is $\mu_{2,w_2}$. Moreover, for every $w_2\in W_2$,
$$
   q_{1,\pi_1(w_2)}(z_1)
   =
   r_{1,w_2}(x_{w_2})
$$
for $\Lambda$-a.e.
$(z_1,(x_w)_{w\in W_2})$.
The joining $\Lambda$ need not be ergodic. Let
\beq\label{e:abc}
   \Lambda=\int_\Omega \Lambda_\omega\,dP(\omega)
\eeq
be its ergodic decomposition. Since $S_1$ is ergodic, the first
marginal of $\Lambda_\omega$ is equal to $\eta_1$ for $P$-a.e.
$\omega$. Likewise, since every $T_{2,w_2}$ is ergodic, the
$w_2$-coordinate marginal of $\Lambda_\omega$ is equal to
$\mu_{2,w_2}$ for $P$-a.e. $\omega$. As $W_2$ is countable, there
exists $\omega_0\in\Omega$ for which all these marginal properties
hold simultaneously. We may also choose $\omega_0$ so that
$$
   q_{1,\pi_1(w_2)}(z_1)
   =
   r_{1,w_2}(x_{w_2})
   \qquad\text{for every }w_2\in W_2$$
holds $\Lambda_{\omega_0}$-a.e.
Let $S_2$ denote the automorphism
$S_1\times\prod_{w_2\in W_2}T_{2,w_2}$
considered with the ergodic invariant measure
$\Lambda_{\omega_0}$. Define
$r_1:S_2\to S_1$
to be the projection onto the first coordinate and, for each
$w_2\in W_2$, let
$q_{2,w_2}:S_2\to T_{2,w_2}$
be the projection onto the $w_2$-coordinate.
For each $w_2\in W_2$, the measure $\Lambda$ is concentrated on
$$
F_{w_2}:=
\left\{
(z_1,(x_v)_{v\in W_2}) :
q_{1,\pi_1(w_2)}(z_1)=r_{1,w_2}(x_{w_2})
\right\}.$$
Hence, in view of \eqref{e:abc}, we have
$\Lambda_\omega(F_{w_2})=1$ for $P$-a.e.\ $\omega$.
Since $W_2$ is countable, we may choose $\omega_0$ so that this holds
simultaneously for all $w_2\in W_2$. Therefore
\[
q_{1,\pi_1(w_2)}\circ r_1
=
r_{1,w_2}\circ q_{2,w_2}
\qquad
\Lambda_{\omega_0}\text{-a.e.}
\]
for every $w_2\in W_2$.
Thus $S_2$ is an ergodic common extension of all systems
$T_{2,w_2}$, it is an extension of $S_1$, and the corresponding
factor maps form the required commuting diagrams.

Continue this procedure inductively.
We obtain an inverse  sequence of probability countable spaces
$$
\begin{CD}
(W_1,\kappa_1)@<\pi_1<<(W_2,\kappa_2)@<\pi_2<<(W_3,\kappa_3)@<\pi_3<<\cdots,
\end{CD}
$$
a sequence of families $( T_{n,w_n})_{w_n\in W_n}$ of ergodic transformations,
a sequence of ergodic transformations
$$
\begin{CD}
S_1@<r_1<< S_2@<r_2<< S_3@<r_3<< \cdots,
\end{CD}
$$
and a sequence of  mappings $q_{n,w_n}$ from the space of $S_n$ onto the space of $T_{n,w_n}$,  $w_n\in W_n$,
such that

---   $\bigsqcup_{w_n\in W_n}T_{n,w_n}$ is the  ergodic decomposition of
 $T_n$,

--- $T_{n,w_n}$ is an extension of $T_{n-1, \pi_{n-1}(w_n)}$,

---  $q_{n,w_n}\circ S_n=T_{n,w_n}\circ q_{n,w_n}$  for each $w_n\in W_n$ and

--- the following diagram commutes for each $n$:
\begin{equation}\label{comD}
\begin{CD}
S_{n-1} @<r_{n-1}<< S_{n}\\
@V{q_{n-1,\pi_{n-1}(w_{n})}}VV @VVq_{n,w_{n}}V\\
T_{n-1,\pi_{n-1}(w_{n})} @<r_{n-1,w_n}<<  T_{n,w_{n}}
\end{CD}
\end{equation}
Let $S$ be the inverse limit of $(S_n)_{n=1}^\infty$.
Then $S$ is an ergodic transformation.
The space
$$
(W,\kappa):={\rm liminv}_{n\to\infty}(W_n,\kappa_n)
$$
is the space of ergodic components of $R$.
Indeed, if  $W\ni w=(w_n)_{n=1}^\infty$ then $\pi_n(w_{n+1})=w_n$
and
the $w$-ergodic component of $R$ is  the projective limit of the sequence
$$
\begin{CD}
T_{1,w_1} @<r_{1,w_2}<<  T_{2,w_{2}}@<r_{2,w_3}<<\cdots.
\end{CD}
$$
Hence, the component is a factor of $S$ in view of the commutative diagram~(\ref{comD}).
Thus, $S$ is the common extension of all ergodic components of $R$.

\end{Remark}

In the following example we provide an inverse sequence of automorphisms whose ergodic components are all isomorphic to a fixed ergodic automorphism $S$ but the inverse limit (which is enclosed) has uncountably many non-isomorphic ergodic components.

\begin{Example}
We construct here an  ergodic automorphism $S$ and an
inverse sequence $I\times S\leftarrow I\times S\leftarrow\cdots$
such that:

--- each arrow is  a finite-to-one extension,

--- the ergodic components of the inverse limit $R$ of this sequence
are pairwise non-isomorphic.\footnote{Thus,   all ergodic components of all  transformations in the sequence are isomorphic to each other. Of course, $R$ has uncountably many ergodic components because we assume that  $I$  is defined on a non-atomic standard measure space.}

Let $T$ be a 2-fold simple transformation on a standard probability space $(X,\mu)$.
Suppose that the centralizer $C(T)$ of $T$ is isomorphic to $\bigoplus_{n=1}^\infty\Bbb Z$.\footnote{For examples of simple $T$ with $C(T)$ isomorphic to $\Bbb Z^d$  we refer to \cite{Mad}. In the case $d=\infty$ the construction is similar.}
Let $\mathcal P$ denote the set of prime numbers.
Fix a mapping $\mathcal P\ni p\mapsto R_p\in C(T)$ such that
 $T, R_2,R_3,\dots$ is a family of independent generators of $C(T)$.
It follows from \cite{Dan} that there exist an ergodic  cocycle $\phi \colon X\to\Bbb T$ and a family of Borel  mappings $a_p \colon X\to\Bbb T$ such that
\beq\label{sas0}
\phi(R_px)=a_p(x)^{-1}\phi(x)^{p}a_p(Tx)
\eeq
at a.e.\ $x$ for each $p\in\mathcal P$.
Denote by $T_\phi$ the $\phi$-skew product extension of $T$: $T_\phi(x,z)=(Tx,\phi(x)z)$.
Then $T_\phi$ is an ergodic automorphism of $(X\times\Bbb T,\mu\otimes\text{Leb})$.\footnote{\label{f13} Note that since $T$ is 2-fold simple,  the centralizer $C(T_\phi)$ consists of the powers of $T_\phi$ and the rotations on the second coordinate. Indeed, the
elements $R_2^{a_2}\cdots R_q^{a_q}$  ($a_j\geq0$) lift to non-invertible elements that commute with $T_\phi$, while their inverses do not lift at all.}
Define mappings $\pi_p \colon X\times\Bbb T\to X\times\Bbb T$
by setting
$$
\pi_p(x,z):=(R_px,z^{p}a_p(x))
$$
Then $\pi_p$ is $p$-to-one, it preserves the product measure
$\widetilde\mu:=\mu\otimes\text{Leb}$
and $\pi_p T_\phi=T_\phi\pi_p$ for each $p\in\mathcal P$.
Fix a sequence $\boldsymbol p:=(p_n)_{n=1}^\infty$ with $p_n\in\mathcal P$ for every $n$.
Then an inverse sequence of dynamical systems
$$
\begin{CD}
(X\times\Bbb T,\widetilde\mu,T_\phi)@<\pi_{p_1}<<
(X\times\Bbb T,\widetilde\mu, T_\phi )@<\pi_{p_2}<<
\cdots.
\end{CD}
$$
is well defined.
Denote by $(X_{\boldsymbol p}, \mu_{\boldsymbol p},T_{\boldsymbol p})$ the corresponding inverse limit.
Then $(X_{\boldsymbol p}, \mu_{\boldsymbol p},T_{\boldsymbol p})$ is an ergodic dynamical system.
We now describe the structure of this system as a compact group extension of $T$.
Let $G_{\boldsymbol p}$ be the inverse limit of the inverse sequence of compact Abelian groups
$$
\begin{CD}
\Bbb T @<\widehat{p_1}<< \Bbb T @<\widehat{p_2}<< \Bbb T @<\widehat{p_3}<<\cdots,
\end{CD}
$$
where   $\widehat p_n$ denotes the homomorphism
$\Bbb T\ni z\mapsto z^{p_n}\in\Bbb T$ for each $n$.
If  $\boldsymbol p$ and  $\boldsymbol q$ are two sequences
of primes without repetitions then
$G_{\boldsymbol p}$ and $G_{\boldsymbol q}$ are
isomorphic if and only if the set $\{p_1,p_2,\dots\}\triangle \{q_1,q_2, \dots\}$
is finite (see Corollary~3 in \cite{Be-Zu}), also \cite{He-Ri}.

Fix a Borel cross-section $s_n \colon \Bbb T\to\Bbb T$ of
 $\widehat p_n$.
Let
$$
b_n(x):=\prod_{k=1}^{n-1}s_{n-1}\circ s_{n-2}\circ
\cdots\circ  s_k(a_{p_k}(R^{-1}_{p_1}\cdots R^{-1}_{p_k}(x))).
$$
We define Borel mappings $\phi_n \colon X\to\Bbb T$ by setting $\phi_1:=\phi$
and
$$
\phi_n(x)=b_n(x)^{-1}\phi(R_{p_1}^{-1}\cdots R_{p_{n-1}}^{-1}x)   b_n(Tx)
$$
if $n>1$.

We now verify that
\beq \label{sas4}
\widehat p_{n-1}\circ\phi_n=\phi_{n-1},
\qquad n>1.
\eeq
Indeed,
since $\widehat p_{n-1}$ is a homomorphism and $\widehat p_{n-1}\circ s_{n-1}=\operatorname{Id}_{\mathbb T}$,
the definition of $b_n$ gives
\beq\label{tag1}
\begin{aligned}
\widehat p_{n-1}(b_n(x))
&=
\prod_{k=1}^{n-2}
(s_{n-2}\circ\cdots\circ s_k)
\left(
a_{p_k}\left(
R_{p_1}^{-1}\cdots R_{p_k}^{-1}x
\right)
\right)
\\
&\qquad\cdot
a_{p_{n-1}}\left(
R_{p_1}^{-1}\cdots R_{p_{n-1}}^{-1}x
\right)
\\
&=
b_{n-1}(x)\,
a_{p_{n-1}}\left(
R_{p_1}^{-1}\cdots R_{p_{n-1}}^{-1}x
\right).
\end{aligned}
\eeq
Put
\[
p:=p_{n-1}
\qquad\text{and}\qquad
B:=R_{p_1}^{-1}\cdots R_{p_{n-2}}^{-1}x.
\]
Since the transformations $R_{p_j}$ commute,
$$
R_p^{-1}B
=
R_{p_1}^{-1}\cdots R_{p_{n-1}}^{-1}x.
$$
Using \eqref{sas0}
with $y=R_p^{-1}B$, we obtain
$$
\phi(R_p^{-1}B)^p
=
a_p(R_p^{-1}B)\,
\phi(B)\,
a_p(TR_p^{-1}B)^{-1}.
$$
Therefore
\beq\label{tag2}
\begin{aligned}
&\phi\left(
R_{p_1}^{-1}\cdots R_{p_{n-1}}^{-1}x
\right)^{p_{n-1}}
\\
&\qquad=
a_{p_{n-1}}\left(
R_{p_1}^{-1}\cdots R_{p_{n-1}}^{-1}x
\right)
\phi\left(
R_{p_1}^{-1}\cdots R_{p_{n-2}}^{-1}x
\right)
\\
&\qquad\qquad\cdot
a_{p_{n-1}}\left(
R_{p_1}^{-1}\cdots R_{p_{n-1}}^{-1}Tx
\right)^{-1},
\end{aligned}
\eeq
where we have used the fact that every $R_p$ commutes with $T$.
Now, using \eqref{tag1} and \eqref{tag2}, 
we get
$$
\begin{aligned}
\widehat p_{n-1}(\phi_n(x))
&=
\widehat p_{n-1}(b_n(x))^{-1}
\phi\left(
R_{p_1}^{-1}\cdots R_{p_{n-1}}^{-1}x
\right)^{p_{n-1}}
\widehat p_{n-1}(b_n(Tx))
\\
&=
\left[
b_{n-1}(x)\,
a_{p_{n-1}}\left(
R_{p_1}^{-1}\cdots R_{p_{n-1}}^{-1}x
\right)
\right]^{-1}
\\
&\qquad\cdot
a_{p_{n-1}}\left(
R_{p_1}^{-1}\cdots R_{p_{n-1}}^{-1}x
\right)
\phi\left(
R_{p_1}^{-1}\cdots R_{p_{n-2}}^{-1}x
\right)
\\
&\qquad\cdot
a_{p_{n-1}}\left(
R_{p_1}^{-1}\cdots R_{p_{n-1}}^{-1}Tx
\right)^{-1}
\\
&\qquad\cdot
b_{n-1}(Tx)\,
a_{p_{n-1}}\left(
R_{p_1}^{-1}\cdots R_{p_{n-1}}^{-1}Tx
\right)
\\
&=
b_{n-1}(x)^{-1}
\phi\left(
R_{p_1}^{-1}\cdots R_{p_{n-2}}^{-1}x
\right)
b_{n-1}(Tx)
\\
&=
\phi_{n-1}(x).
\end{aligned}
$$
Thus \eqref{sas4} follows.

Hence, a Borel mapping $\phi_{\boldsymbol p} \colon X\to G_{\boldsymbol p}$
is well defined\footnote{As, by \eqref{sas4}, it takes values in the inverse limit $G_{\boldsymbol p}$.} by setting
$$
\phi_{\boldsymbol p}(x):= (\phi_n(x))_{n=1}^\infty\quad\text{for each $x\in X$.}
$$
It is routine to check that $(X_{\boldsymbol p}, \mu_{\boldsymbol p},T_{\boldsymbol p})$ is naturally isomorphic to
the skew product
$(X\times G_{\boldsymbol p}, \mu\otimes\lambda_{G_{\boldsymbol p}},
T_{\phi_{\boldsymbol p}})
$.
Indeed, a point of the inverse limit space \(X_{\mathbf p}\) is a sequence
$
\bigl((x_n,z_n)\bigr)_{n\ge1}\in (X\times\mathbb T)^{\mathbb N}
$
satisfying
$$
x_n=R_{p_n}x_{n+1},
\qquad
z_n=z_{n+1}^{p_n}a_{p_n}(x_{n+1})
$$
for every \(n\ge1\). In particular, if \(x:=x_1\), then
$x_n=
R_{p_1}^{-1}\cdots R_{p_{n-1}}^{-1}x.$
The natural isomorphism
$
\Psi:X_{\mathbf p}\longrightarrow X\times G_{\mathbf p}
$
is given by
$$
\Psi\left(\bigl((x_n,z_n)\bigr)_{n\ge1}\right)
:=
\left(
x_1,\,
\bigl(b_n(x_1)z_n\bigr)_{n\ge1}
\right).
$$
Indeed, the relations defining the functions \(b_n\) imply that
$
\bigl(b_n(x_1)z_n\bigr)_{n\ge1}\in G_{\mathbf p}.
$
The inverse map is given by
\[
(x,(g_n)_{n\ge1})
\longmapsto
\left(
\left(
R_{p_1}^{-1}\cdots R_{p_{n-1}}^{-1}x,\,
b_n(x)^{-1}g_n
\right)
\right)_{n\ge1}.
\]

We now describe the centralizer of $T_{\phi_{\mathbf p}}$. By the
standard description of centralizers of compact group extensions over
2-fold simple transformations (see, for instance, \cite{Si}),
each $Q\in C(T_{\phi_{\mathbf p}})$ is an affine lift of some
$R\in C(T)$ and hence has the form
\[
   Q(x,g)=(Rx,A(g)b(x)),
\]
where $A\in\operatorname{Aut}(G_{\mathbf p})$ and
$b:X\to G_{\mathbf p}$ is measurable. Since the primes $p_n$ are
pairwise distinct, the only automorphisms of $G_{\mathbf p}$ are the
identity and the inversion.
Let
\[
   \operatorname{pr}_1:G_{\mathbf p}\to\mathbb T
\]
be the first coordinate projection. Since
$\operatorname{pr}_1\circ\phi_{\mathbf p}=\phi$, the map
\[
   (x,g)\longmapsto (x,\operatorname{pr}_1(g))
\]
is a factor map from $T_{\phi_{\mathbf p}}$ onto $T_\phi$. Therefore,
$Q$ induces on this factor an element of $C(T_\phi)$ (indeed, $A=\pm{\rm Id}$ preserves the kernel of $p_1$). By the choice of
the cocycle $\phi$ (see footnote~\ref{f13}), every element of $C(T_\phi)$ is
a composition of a power of $T_\phi$ and a rotation in the second
coordinate. Consequently,
$R=T^m$
for some $m\in\mathbb Z$, and necessarily $A=\operatorname{Id}$.
Thus $Q$ and $T_{\phi_{\mathbf p}}^m$ are two lifts of the same
element $T^m\in C(T)$ with the same group automorphism
$\operatorname{Id}_{G_{\mathbf p}}$. By \cite[Corollary~3.12]{Dan},
they differ by a constant rotation in the $G_{\mathbf p}$-coordinate.
Hence, there exists $h\in G_{\mathbf p}$ such that
\[
   Q=R_h\circ T_{\phi_{\mathbf p}}^m,
   \qquad
   R_h(x,g):=(x,hg).
\]
Conversely, every such transformation belongs to
$C(T_{\phi_{\mathbf p}})$. Therefore
\[
   C(T_{\phi_{\mathbf p}})
   =
   \{R_hT_{\phi_{\mathbf p}}^m:
      h\in G_{\mathbf p},\ m\in\mathbb Z\}
   \simeq
   \mathbb Z\times G_{\mathbf p}.
\]

It follows that two transformations $T_{\phi_{\boldsymbol p}}$
and $T_{\phi_{\boldsymbol q}}$ are  not isomorphic provided that
the set $\{p_1,p_2,\dots\}\triangle \{q_1,q_2, \dots\}$ is infinite.

We now combine the above inverse limits into a single inverse sequence
whose transformations have mutually isomorphic ergodic components,
while the ergodic components of the inverse limit are pairwise
non-isomorphic.

Let
$Y:=([0,1],\operatorname{Leb}).$
Consider a sequence $(\mathcal P_n)_{n\ge1}$ of refining partitions of
$Y$ into intervals of length $2^{-n}$. These partitions generate the
Borel $\sigma$-algebra of $Y$. Fix a bijection $\iota$ between the
collection of all atoms of all partitions $\mathcal P_n$, $n\ge1$,
and the set of prime numbers.
For $y\in Y$ outside the set of endpoints of the atoms, let
$\iota_n(y)$ denote the prime corresponding to the unique atom of
$\mathcal P_n$ containing $y$. Define
$\vartheta_n:Y\times X\times\mathbb T
      \longrightarrow Y\times X\times\mathbb T$
by
$$
   \vartheta_n(y,x,z)
   :=
   \bigl(y,\pi_{\iota_n(y)}(x,z)\bigr).
$$
Then
$$
   \vartheta_n\circ (I\times T_\phi)
   =
   (I\times T_\phi)\circ\vartheta_n
$$
for every $n$. Thus, we obtain an inverse sequence
$$
   (Y\times X\times\mathbb T,I\times T_\phi)
   \xleftarrow{\vartheta_1}
   (Y\times X\times\mathbb T,I\times T_\phi)
   \xleftarrow{\vartheta_2}\cdots .
$$
Each transformation in this sequence has all its ergodic components
isomorphic to $T_\phi$, and each $\vartheta_n$ is finite-to-one.
Let $(\mathcal Z,\kappa,R)$ be the inverse limit of this sequence.
Since every $\vartheta_n$ leaves the $Y$-coordinate unchanged, there is
a canonical factor map $\pi_Y:\mathcal Z\to Y$.
Moreover,
   $(\pi_Y)_*\kappa=\operatorname{Leb}$.
Disintegrate
$$
\kappa=\int_Y \kappa_y\,d\operatorname{Leb}(y),
$$
where $\kappa_y$ is concentrated on the fiber $\pi_Y^{-1}(y)$.
For a.e.\ $y\in Y$, the system
$$
   \bigl(\pi_Y^{-1}(y),\kappa_y,R\bigr)
$$
is the inverse limit of
$$
   (X\times\mathbb T,\widetilde\mu,T_\phi)
   \xleftarrow{\pi_{\iota_1(y)}}
   (X\times\mathbb T,\widetilde\mu,T_\phi)
   \xleftarrow{\pi_{\iota_2(y)}}\cdots .
$$
Hence, by the construction above,
$$
   \bigl(\pi_Y^{-1}(y),\kappa_y,R\bigr)
   \simeq
   T_{\phi_{\iota(y)}},
   \qquad
   \iota(y):=(\iota_n(y))_{n\ge1}.
$$
In particular, these fiber systems are ergodic, so the above
disintegration is the ergodic decomposition of $R$.

Let $B\subset Y$ be the conull set obtained by removing all endpoints
of the atoms of the partitions $\mathcal P_n$. If $y,y'\in B$ and
$y\neq y'$, then, since the partitions are refining and generate the
Borel $\sigma$-algebra, there exists $N$ such that $y$ and $y'$ belong
to different atoms of $\mathcal P_n$ for every $n\ge N$. Since
$\iota$ is one-to-one on the collection of all atoms, it follows that
the set $
   \{\iota_n(y):n\ge1\}
   \cap
   \{\iota_n(y'):n\ge1\}$
is finite. Consequently, the set
$$
   \{\iota_n(y):n\ge1\}
   \triangle
   \{\iota_n(y'):n\ge1\}
$$
is infinite and therefore,
the automorphisms
$T_{\phi_{\iota(y)}}$ and
   $T_{\phi_{\iota(y')}}$
are non-isomorphic.

Thus, the ergodic components of $R$ are pairwise non-isomorphic on the
conull set $B$, whereas all ergodic components of every transformation
in the approximating inverse sequence are isomorphic to the same
ergodic transformation $T_\phi$.
\end{Example}

\subsection{Kolmogorov property implies Markov enclosedness}
We have already observed that Bernoullicity of ergodic components implies enclosedness, while the Kolmogorov property does not (in general); we will show now that the Kolmogorov property of ergodic components implies Markov enclosedness.

Let $T$ be an arbitrary automorphism of a standard probability space $\xbm$.
Furnish  the space $W:=\{-1,1\}^{\Z}$  with the Bernoulli measure $m=(\frac12(\delta_1+\delta_{-1}))^{\otimes\Z}$ and the shift $B$.
For any Borel measurable family of measures $x\mapsto Q_x\in M(W)$ set
$$
\la:=\int_X\delta_x\otimes Q_x\, d\mu(x),$$
i.e. $\la(A\times C)=\int_A Q_x(C)\,d\mu(x)$ for each $A\in\cb$ and a Borel $C\subset W$.

\begin{Lemma}\label{l:kol1} $\la\in J(T,B)$ if and only if \begin{enumerate}
\item $Q_{Tx}=B_\ast Q_x$ for $\mu$-a.e.\ $x\in X$,
\item For each $n_1<\ldots <n_k$, $e_1,\ldots, e_k\in\{-1,1\}$, we have
    $$
    \int_X Q_x([\omega_{n_1}=e_1,\ldots,\omega_{n_k}=e_k])
    \,d\mu(x)=2^{-k}.$$
\end{enumerate}
\end{Lemma}
\begin{proof} The marginals of $\lambda$ are $\mu$ and $\int_X Q_x\,\d\mu(x)$, so the second condition tells us that this marginal is $m$. Finally,
$$(T\times B)_\ast\la=\int_X\delta_{Tx}\otimes B_\ast Q_x\,d\mu(x)=\int_X \delta_x\ot B_\ast Q_{T^{-1}x}\,d\mu(x).$$
Hence, by the uniqueness of disintegration, $\la$ is $T\times B$-invariant if and only if 1.\ is satisfied.
\end{proof}

 Denote by $\pi_0:W\to\{-1,1\}$ the projection onto the $0$-coordinate, i.e.
$\pi_0(\omega)=\omega_0$.

\begin{Th}\label{t:AIkol}
If a.e. ergodic component of $T$ is Kolmogorov then $T$ is Markov enclosed.\end{Th}
\begin{proof} Let
$$
\mu=\int_\Gamma\mu_\gamma\,d\PP(\gamma)$$
the ergodic decomposition of $\mu$.
Let $H_T:=L^2(X,\mu)\ominus L^2({\rm Inv}_\mu)$.
If $\la\in J(B,T)$ then we disintegrate $\lambda$ relative to $\mu$, i.e.
$$
\la=\int_X \la_x\ot \delta_x\,d\mu(x),
$$
for some Borel mapping $X\ni x\mapsto\lambda_x\in M(W)$.
Since $m$ is ergodic and $\int_W\pi_0\,dm=0$, we have $\Phi_{\la}(\pi_0)\in H_T$.
 We intend to show that
\beq\label{ai1}
H_T=\ov{\rm span}\{\Phi_{\lambda}(\pi_0)\colon \la\in J(B,T)\}.\eeq
In order to obtain \eqref{ai1}, it suffices to prove  that  for each real $0\ne f\in H_T$ we can find $\la\in J(B,T)$ such that
\beq\label{ai2}
\int_X f\cdot \Phi_{\la}(\pi_0)\,d\mu>0.
\eeq
Let $A:=[f>0]$. Since $f\perp L^2({\rm Inv}_\mu)$, 
$$
\int_X f\,d\mu_\gamma=0\text{ for a.e. }\gamma\in\Gamma.
$$
If $f\neq0$ in $L^2(\mu_\gamma)$ for some $\gamma\in\Gamma$  then $f$ takes both signs  on sets of positive measure, whence $0<\mu_\gamma(A)<1$.
The set of such $\gamma$ has to have positive $\PP$-measure because $f\neq0$ in $L^2(\mu)$. On each ergodic component which is Kolmogorov, the partition $\alpha:=\{A,A^c\}$ generates a {\bf non-trivial} factor, whence
$h_{\mu_\gamma}(T,\alpha)>0$. It follows that
\beq\label{ai3}
h_{\mu}(T,\alpha)\geq \int_\Gamma h_{\mu_\gamma}(T,\alpha)\, \,d\PP(\gamma)>0.\eeq
Let
$$
a_n:=1_A\circ T^n,\;\cf_n:=\sigma(a_j\colon j\leq n),\;p:=\EE_\mu(a_0|\cf_{-1}),\; D=a_0-p.
$$
Of course, $0\le p\le 1$ and $-1\le D\le 1$.
From the formula on the entropy of partition via the past, we obtain
$$
h_\mu(T,\alpha)=\int_X(-p(x)\log p(x)-(1-p(x))\log(1-p(x))\,d\mu(x).$$
Hence, in view of \eqref{ai3}, it follows that
\beq\label{ai3a}
\mu(\{x\colon 0<p(x)<1\})>0.
\eeq
Note  that for each $x\in A$, we have that $D(x)=1-p(x)\geq0$, while for each $x\in A^c$, we have that $D(x)=0-p(x)\leq0$.
Therefore,  $f\cdot D\geq0$ everywhere.
Moreover,  if $f\cdot D=0$ almost everywhere then  $p=1_A$ almost everywhere.
The latter means that $A$ is $\mathcal F_{-1}$-measurable.
This implies, in turn, that $h_\mu(T,\alpha)=0$, a contradiction.
Hence, $f\cdot D$ is strictly positive on a set of positive measure.
Therefore, $\int_Xf\cdot D\,d\mu>0$.

It remains to show that there is $\la\in J(B,T)$ such that $\Phi_\lambda(\pi_0)=D$.
Given $n\in\Bbb Z$, let  $D_n:=D\circ T^n$.
 For each $x\in X$,  we define an infinite product  measure $Q_x$ on $W$ by setting
$$
Q_x:=\bigotimes_{n\in\Bbb Z}\left(\frac{1-D_n(x)}2,\frac{1+D_n(x)}2\right).
$$
Using Lemma~\ref{l:kol1}, we now check that if we define
$$
\la:=\int_X Q_x\ot\delta_x\, d\mu(x),
$$
 then $\la\in J(B,T)$.
 Condition~1 is checked straightforwardly.
Let us  verify condition 2.
Take
 $n_1<\ldots<n_k$ and $e_1,\ldots, e_k=\pm1$.
 We have that
$$
\aligned
\int_X Q_x(\omega_{n_1}&=e_1,\ldots,\omega_{n_k}=e_k)\,d\mu(x)
=
\int_X \prod_{i=1}^k\Big(\frac{1+e_iD_{n_i}(x)}2\Big)\,d\mu(x)\\
&=
\int_X \EE_\mu\Big(\prod_{i=1}^k\Big(\frac{1+
e_iD_{n_i}(x)}2\Big)|\cf_{n_k-1}\Big)\,d\mu(x)\\
&=
\int_X \prod_{i=1}^{k-1}\Big(\frac{1+e_iD_{n_i}(x)}2\Big)
\EE_\mu\Big(\frac{1+e_kD_{n_k}(x)}2|\cf_{n_k-1}\Big)\,d\mu(x)\\
&=
\frac12 \int_X \prod_{i=1}^{k-1}\Big(\frac{1+e_iD_{n_i}(x)}2\Big)\,d\mu(x)
\endaligned
$$
since $\EE_\mu(D_j|\cf_{j-1})=0$ for each $j$.
 We deduce the claim by induction.

Moreover,
$$\Phi_\lambda(\pi_0)(x)=\int_W \pi_0(\omega)\,dQ_x(\omega)=Q_x([\omega_0=1])-Q_x([\omega_0=-1])=D(x),$$
which completes the proof in view of Proposition~\ref{p:jjm}~(ii).
\end{proof}

We note that Theorem~\ref{t:AIkol} answers in negative a question from \cite{FrLe}:
whether each Markov quasi-image of a Bernoulli automorphism is Bernoulli.
As another  byproduct, we obtain the following characterization of the $K$-automorphisms.

\begin{Cor}\label{cor:K-B}
Let $T$ be an ergodic automorphism of a standard probability space.
Then $T$ is Kolmogorov if and only if it is a Markov quasi-image of the Bernoulli automorphism $B$.
\end{Cor}

\begin{proof} 
It follows from the proof of
Theorem~\ref{t:AIkol} (cf.\ \eqref{ai1}) that
there  exist $\lambda_i\in J(B,T)$
so that the set of $\Phi_{\lambda_i}(\pi_0)$, $i\geq1$, is linearly dense in $L^2_0(X,\mu)$.
By considering then the infinite Cartesian product $(B^{\otimes\N},m^{\otimes \N})$, we can define one joining $\rho\in J(B^{\otimes\N},T)$, $\rho:=\sum_{i\geq1}\frac1{2^i}\widetilde{\lambda}_i$, where $\widetilde{\lambda}_i$ is just the joining $\lambda_i$ of the $i$-th coordinate of $B^{\otimes\N}$ with $T$ completed by taking the product measure elsewhere.
 It easily follows that ${\rm Im}\,\Phi_\rho$ is dense in $L^2(X,\mu)$.
 Furthermore, by \cite{RyTh}, there is a joining $\eta\in J(B,B^{\otimes\N})$, such that $\Phi_\eta$ has dense range.
 Therefore, $\Phi_\rho\circ\Phi_\eta$ has also dense range.
 Thus, $T$ is the   Markov quasi-image of  $B$.
The converse follows from  \cite{FrLe}.
\end{proof}

\section{Proof of Theorem~\ref{corollary:g}}
We need the following result.

\begin{Lemma}\label{l:nowyF} Under the assumption on  $\bfu$ and  $\mathcal F$, if $(T,\nu)\in\mathcal F_{\rm ec}$ is  Markov enclosed, then for each $\kappa\in V(\mathbf u)$,  for each \(\rho\in J((T,\nu),(S,\kappa))\) and each $f\in L^2(\nu)$, we have
$$
\int_{X\times X_{\mathbf u}} f(x)\,\pi_0(z)\,d\rho(x,z)=0.
$$ \end{Lemma}
\begin{proof} Let $\kappa\in V(\mathbf u)$. We obviously have
$\mathrm{UE}\cap\mathscr C_{\cf_{\rm ec}}
=\mathrm{UE}\cap\mathscr C_{\mathcal F}$.
Hence, we can apply Proposition~6.8 from \cite{Go-Le-Ru} to $\cf_{\rm ec}$: for the function
$$
q:=\mathbb E_\kappa\!\left(\pi_0\mid\mathcal A_{\cf_{\rm ec}}(S,\kappa)\right)
$$
we obtain that $\Phi_\tau^*q=0$ for each {\bf ergodic} automorphism $R$ and each $\tau\in J(R,(S,\kappa))$.~\footnote{This is the operator translation of the condition $q\perp F_{\rm we}(S,\kappa)$ from \cite{Go-Le-Ru}.}

Let us take now $\rho\in J((T,\nu),(S,\kappa))$ and let $g:=\Phi_\rho^*\pi_0$. Since $(T,\nu)\in\cf_{\rm ec}$, the image of $\Phi_\rho$ is contained in $L^2(\mathcal A_{\cf_{\rm ec}}(S,\kappa))$. It follows that $\pi_0-q\perp {\rm Im} \Phi_\rho$, whence $g=\Phi_\rho^*q$. Consider any ergodic $R$  and an arbitrary $\lambda\in J(R,(T,\nu))$. The composition $\Phi_\rho\Phi_\lambda$ is the Markov operator  corresponding to the joining $\tau\in J(R,(S,\kappa))$ given by the projection of the relative product over the common factor $(T,\nu)$ on the bounding coordinates. Thus
$$
\Phi_\lambda^*g
=(\Phi_\rho\Phi_\lambda)^*q
=\Phi_\tau^*q
=0.
$$
It follows that $g$ is orthogonal to the images of all $\Phi_\lambda$. In view of  Proposition~\ref{p:jjm}~(ii), we obtain $g\in L^2(\operatorname{Inv}_\nu)$.

On the other hand, we have assumed \eqref{e:ujeden}, which yields $\mathbb E_\kappa(\pi_0\mid\operatorname{Inv}_\kappa)=0$.
Since $\Phi_\rho^*$ intertwines Koopman operators, by using the von Neumann theorem (we apply it to $\Phi_\rho^\ast(\pi_0)$ and to $\pi_0$), we obtain
$$
g
=\mathbb E_\nu(g\mid\operatorname{Inv}_\nu)
=\Phi_\rho^*\,\mathbb E_\kappa(\pi_0\mid\operatorname{Inv}_\kappa)
=0.$$
Since $\int_{X\times X_{\bfu}}f\ot \pi_0\,d\rho=\int_Xf\cdot \Phi_\rho^\ast(\pi_0)\, d\nu=0$, the result follows.
\end{proof}

Note that the first system in the lemma can be an arbitrary automorphism (of a standard probability space) which  belongs to $\cf_{\rm ec}$ and is Markov enclosed.

\begin{proof}[Proof of Theorem~\ref{corollary:g}]
(a) It is enough to notice that any limit of a subsequence of the $\bfu$-weighted correlation averages for
any $x\in X$ and $f\in C(X)$ is of the form $\int_{X\times X_{\bfu}} f\otimes\pi_0\,d\rho$ for a joining with marginals $\nu\in V(x)$ and $\kappa\in V(\mathbf u)$. Hence,  Lemma~\ref{l:nowyF} yields $(X,T)\perp\bfu$.

(b)
As for the second part of Theorem~\ref{corollary:g}, we make a modification in the above proof, by noticing that (we use consecutively:\footnote{We use the fact that a joining of a system $R$ belonging to a characteristic class with an arbitrary $W$ is the relatively independent extension of its restriction to $R$ and the maximal characteristic factor of $W$.} $f$ is in an $\cf_{\rm ec}$-system,  $ \EE(\pi_0|\ca_{\mathcal{F}_{\rm ec}}(S,\kappa))$ is in a $\mathcal{G}$-system by assumption and $\ca_{\mathcal{G}}(T,\nu) \in \cf_{\rm ec}$ since $(T,\nu)\in\cf_{\rm ec}$)
\begin{align*}
\int f\ot\pi_0\, d\rho&=\int f\otimes \EE(\pi_0|\ca_{\mathcal{F}_{\rm ec}}(S,\kappa))\,d\rho\\
&=\int \EE(f|\ca_{\mathcal{G}}(T,\nu))\otimes \EE(\pi_0|\ca_{\cf_{\rm ec}}(S,\kappa))\,d\rho\\
&=
\int \EE(f|\ca_{\mathcal{G}}(T,\nu))\otimes \pi_0\,d\rho.
\end{align*}
We then apply Lemma~\ref{l:nowyF} to the restriction of $\rho$ to the factor
$\ca_{\mathcal{G}}(T,\nu))$ and $(S,\kappa)$. The factor belongs to $\cf_{\rm ec}$ (as $\cf_{\rm ec}$ is closed under taking factors), and by our new assumption it is Markov enclosed, so
$\int \EE(f|\ca_{\mathcal{G}}(T,\nu))\otimes \pi_0\,d\rho=0$.
\end{proof}

\begin{Remark} The proof of the second part requires only that $({\rm UE}\cap \mathcal{C}_{\mathcal{G}})\perp\bfu$. Note however that once this is satisfied and all $\ca_{\cf_{\rm ec}}$-factors of Furstenberg systems of $\bfu$ are in $\mathcal{G}$ then $({\rm UE}\cap \mathcal{C}_{\mathcal{F}})\perp\bfu$. Indeed, starting with a uniquely ergodic $(X,\nu,T)\in\cf$  if $\int f\ot\pi_0\,d\rho\neq 0$, then also
$\int \EE(f|\ca_{\mathcal{G}}(T,\nu))\ot\pi_0\,d\rho\neq0$ and ``rewriting'' this in the form $\int f'\ot\pi_0 \,d\rho'$ using a uniquely ergodic model of the factor $\ca_{\mathcal{G}}(T,\nu)$, we obtain a contradiction with the strong $\bfu$-MOMO property of this model. \end{Remark}

\section{On the main result of \cite{Hu-Ta-Xu}. Proof of Theorem~\ref{t:hutaxu1}}\label{s:Hu-Xu}

\subsection{
Countable measure-theoretic spectrum = almost countability in the sense of Huang-Tan-Xu}\label{s:uncountable}

Let now $(X,T)$ be a topological dynamical system.
For $\nu\in M^e(X,T)$, let $\Lambda(\nu)\subset \Bbb T$ denote the set of eigenvalues of the automorphism $(T,\nu)$.
It is well known that $\Lambda(\nu)$ is a countable subgroup of $\Bbb T$.
Let
$$
\Lambda(X,T):=\bigcup_{\nu\in M^e(X,T)}\Lambda(\nu).
$$

\begin{Th}\label{thm:mainMS}
Assume that $\Lambda(X,T)$
is uncountable.
Then there exists a non-atomic Borel probability measure $P$ on $M^e(X,T)$ such that
for every measurable set $E\subset M^e(X,T)$ with $P(E)=1$ one has
\[
\bigcup_{\nu\in E} \Lambda(\nu)
\quad\text{is uncountable.}
\]
\end{Th}

Before we prove Theorem~\ref{thm:mainMS} we need a lemma.
Let
$$
R:=\{(\nu,\lambda)\in M^e(X,T)\times \Bbb T\colon
 \lambda\in \Lambda(\nu)\}.
$$

\begin{Lemma}\label{lem:analytic}
The set $R$ is  Borel in the product space $M^e(X,T)\times \Bbb T$.
\end{Lemma}
\begin{proof}
Let $\{f_n\}_{n=1}^\infty$ be  a total family of continuous functions on $X$ of modulus~$1$.
This means that the linear space spanned by all $f_n$, $n\in\Bbb N$, is dense in $C(X)$ in the norm topology.
Given $n\in\Bbb N$ and $\nu\in M^e(X,T)$, let $\sigma_{\nu,n}$ denote the  spectral measure of $f_n$ for the automorphism $(T,\nu)$, i.e.\
$\sigma_{\nu,n}\in M(\Bbb T)$ and  (see Section~\ref{f:spectral})
$$
\int_Xf_n\circ T^m\,\cdot\overline{ f_n}\,d\nu=\int_{\Bbb T}z^md\sigma_{\nu,n}
$$
for each $m\in\Bbb Z$.
Then, the mapping $M^e(X,T)\ni \nu\mapsto\sigma_{\nu,n}\in M(\Bbb T)$
is continuous (see \cite{Be-Go-Ru} for details).
Since the measure $\sigma_\nu:=\sum_{n=1}^\infty 2^{-n}\sigma_{\nu,n}$ is a measure of maximal spectral type for $(X,\nu,T)$, it follows that
the mapping
$$
M^e(X,T)\ni \nu\mapsto\sigma_\nu\in M(\Bbb T)
$$
is Borel. Moreover, the mapping $M (\T) \times \T \ni (\rho, z) \to \rho(\{z\})$ is also Borel.\footnote{The sets  $C_n:=\{(x,\la)\in\T\times\T\colon \|x-\la\|<1/n\}$ are open, whence $\raz_{C_n}$ is Borel and therefore $g_n(\rho,\la):=\int_{\T}\raz_{C_n}(x,\la)\,d\rho(x)$ are Borel, $n\geq1$. Finally, $\rho(\{\la\})=\inf_{n\geq1}g_n(\rho,\la)$. }
Since
$$
R=\{(\nu,\lambda)\in M^e(X,T)\times\Bbb T\colon \sigma_\nu(\{\lambda\})>0\},
$$
we deduce that $R$ is Borel.
\end{proof}

\begin{Remark}\label{rem:A1-relative-Fsigma}
In fact, $R$ is an $F_\sigma$ subset relative to
$M^e(X,T)\times\T$.  Write $\Lambda(\nu)$ for the point spectrum
of $(X,\nu,T)$ also when $\nu\in M(X,T)$ is not ergodic, and put
\[
 \mathcal R(X,T):=\{(\nu,z)\in M(X,T)\times\T:
                          z\in\Lambda(\nu)\}.
\]
By \cite[Remark 3.7]{Aa-Da-Ku-Le1}, this full eigenvalue relation
is sigma-compact.  More precisely, choose $\{g_i\}_{i\geq1}$ dense in
$C(X)$ with the supremum norm and let $\sigma_{g_i,\nu}$ denote the
spectral measure of $g_i$ for $(X,\nu,T)$.  The sets
\[
 K_i:=\{(\nu,z)\in M(X,T)\times\T:
             \sigma_{g_i,\nu}(\{z\})\geq\tfrac14\}
\]
are compact by joint upper semicontinuity of the atom masses, and
\[
 \mathcal R(X,T)=\bigcup_{i\geq1}K_i,\qquad
 R=(M^e(X,T)\times\T)\cap\mathcal R(X,T).
\]
Here density detects every unit eigenfunction with atom mass greater
than $1/4$, and a positive atom implies an eigenvalue.
Thus $R$ is a countable union of relatively closed sets.
Moreover, \cite[Remark~3.7]{Aa-Da-Ku-Le1} gives
\[
 \Lambda(X,T)=\pi_{\T}(R)=\pi_{\T}(\mathcal R(X,T)),
\]
and this projection is sigma-compact.
\end{Remark}

\begin{proof}[Proof of Theorem~\ref{thm:mainMS}]
Since $\Lambda(X,T)$ is the projection of $R$ onto the second coordinate, it follows that
$\Lambda(X,T)$ is analytic.
Let $\frak A$ denote the smallest $\sigma$-algebra (of  subsets of  $\Lambda(X,T)$) that contains all analytic (in $\Bbb T$) subsets.
It follows from the Jankov--von Neumann theorem that there exists a  $\frak A$-measurable mapping\footnote{On $M^e(X,T)$ we consider the sigma-algebra of Borel sets.}
$s\colon \Lambda(X,T)\to M^e(X,T)$ such that $(s(\lambda),\lambda)\in R$ for each $\lambda\in \Lambda(X,T)$.
Take a nonatomic probability measure $\mu$ on $\frak A$\footnote{It exists. Indeed, as $\Lambda(X,T)$ is uncountable and analytic,
$\Lambda(X,T)$ contains a Cantor subset $C\subset\T$, see \cite{Ke}, Thm.\ 14.5. Take an arbitrary nonatomic Borel measure $\mu$ on $C$. Then this measure extends on $\frak A$ because each analytic set is universally measurable. Hence, we can consider $\mu$ as a measure on $\frak A$.}.
Then $P:=\mu\circ s^{-1}$ is a well defined Borel measure on $M^e(X,T)$.
Moreover, $P$ is non-atomic. Indeed, for every
$\nu\in M^e(X,T)$,
$s^{-1}(\{\nu\})\subset \Lambda(\nu)$,
and the latter set is countable. Since $\mu$ is non-atomic,
$P(\{\nu\})=\mu\bigl(s^{-1}(\{\nu\})\bigr)=0$.

If $E$ is a Borel subset of  $M^e(X,T)$ and $P(E)=1$ then $\mu(s^{-1}(E))=1$.
 Since $\mu$ is nonatomic, $s^{-1}(E)$ is uncountable.
 On the other hand,
 $s^{-1}(E)\subset \bigcup_{\nu\in E}\Lambda(\nu)$.
\end{proof}

We will say that a topological dynamical system $(X,T)$ has countable {\em measure-theoretic spectrum} if $\Lambda(X,T)=\bigcup_{\nu\in M^e(X,T)}\Lambda(\nu)$ is countable.
\begin{Remark}\label{r:ACequiv}
It follows from Theorem~\ref{thm:mainMS} that $(X,T)$ is almost countable in the sense of Huang, Tan and Xu \cite{Hu-Ta-Xu} if and only if it has countable measure-theoretic spectrum.
\end{Remark}

\subsection{$\mathcal{K}_{\rm
rel}(T)=\mathcal{K}(T)$ for all invariant measures implies logarithmic strong $\mob$-MOMO}\label{s:hutaxu}

Let us recall that, for an automorphism $T$ acting on $\xbm$, we denote by $\ck(T)$ its Kronecker factor and by $\ck_{\rm rat}(T)$,  its rational Kronecker factor, that is, the largest factor with rational discrete spectrum.  We write $\Lambda(T)$ for the point spectrum of $T$ and $\Lambda_{\rm irr}(T)$ for the irrational part of $\Lambda(T)$. Moreover, we denote by $\mathcal{K}_{\rm rel}(T)$ the relative (with respect to the sigma-algebra of invariants sets) Kronecker factor of $T$.
Note that by  \cite{Aa-Da-Ku-Le1}, $\ck_{\rm rel}(T)=\ca_{{\rm {\bf DISP}}_{\rm ec}}(T)$.

\subsubsection{Lemmas}\label{s:lemmas}
In the lemmas below we will assume that $T$ is an automorphism of $\xbm$ with $\mu=\int\mu_\gamma\,d\PP(\gamma)$ being its ergodic decomposition.

Let us recall that if $R\in{\bf  {\rm DISP}}_{\rm ec}$, then $R\in{\bf  {\rm DISP}}$ if and only if $R$ is enclosed \cite{Aa-Da-Ku-Le1}. Hence, we obtain the following.

\begin{Lemma}\label{l:hutaxu1}
We have $\ck_{\rm rel}(T)=\ck(T)$ if and only if there exists  $\Gamma_0\subset \Gamma$, $\PP(\Gamma_0)=1$, such that $\bigcup_{\gamma\in\Gamma_0}\Lambda(T,\mu_\gamma)$ is countable (if and only if the set $\bigcup_{\gamma\in\Gamma_0}\Lambda_{irr}(T,\mu_\gamma)$ is countable).
\end{Lemma}

The five lemmas below (except for Lemma~\ref{l:hutaxu3}) come from \cite{Hu-Ta-Xu}, we give short proofs.

\begin{Lemma}\label{l:hutaxu2}
Let $g\in L^2\xbm$. Then
\[
g\perp L^2(\ck_{\rm rat}(T)) \iff g\perp L^2(\ck_{\rm rat}(T,\mu_\gamma)) \text{ for }\PP\text{-a.a. }\gamma\in\Gamma.
\]
\end{Lemma}
\begin{proof}
Recall that $g\perp L^2(\ck_{\rm rat}(T))$ iff $\sigma_g(\{\lambda\})=0$ for each $\lambda\in\T$ rational (cf.\ \eqref{mutualsing}). The result now follows immediately from Lemma~\ref{l:mutualsing} and the equality  $\int j(z)\,d\sigma_g(z)=
\int\Big(\int j(z)\,d\sigma_{g,\gamma}(z)\Big)\,d\PP(\gamma)$
for $j=\raz_{\{\lambda\}}$.
\end{proof}

Recall that, for ergodic automorphisms, ``pro-nil'' and
``$\infty$-step pro-nilsystem'' are synonymous, as specified
in the Introduction; see also [12, Appendix A.3].
We will use the following property, proved in \cite[Lemma 6.1(i)]{Fr-Ho}:
\begin{Lemma} \label{l:hutaxu3}
Suppose that $T$ is an ergodic $\infty$-step pro-nil system, that $S$ acting on $\ycn$ is ergodic with
$\Lambda_{\rm irr}(T)\cap\Lambda_{\rm irr}(S)=\emptyset.$
Then, for all $\rho\in J(T,S)$, we have
$$ \int f\ot g\,d\rho=0$$
for all  $f\in L^2\xbm$ satisfying $f\perp L^2(\ck_{\rm rat}(T))$ and all $g\in L^2\ycn$.
\end{Lemma}

From this lemma we deduce the following.

\begin{Lemma}\label{l:hutaxu4}
Suppose that $T$ is an ergodic $\infty$-step pro-nil system, that $S$ acting on $\ycn$ is ergodic with
$\Lambda_{\rm irr}(T)\cap\Lambda_{\rm irr}(S)=\emptyset.$
 Then
for all $\rho\in J(T,S)$, we have
$$ \int f\ot g\,d\rho=0$$
for all $f\in L^2\xbm$ and all $g\in L^2\ycn$ satisfying $g\perp L^2(\ck_{\rm rat}(S))$.
\end{Lemma}
\begin{proof} We have that
$$
\int f\ot g\,d\rho=\int f_1\ot g\,d\rho+\int f_2\ot g\,d\rho,
$$
where $f_1\in L^2(\ck_{\rm rat}(T))$ and $f_2\perp L^2(\ck_{\rm rat}(T))$.
Now, the first integral is zero  in view of
\eqref{mutualsing}, since the spectral measure of $f_1$ is concentrated on the set of roots of unity, while the spectral measure of $g$ has no atom there.
 The second integral vanishes thanks to  Lemma~\ref{l:hutaxu3}.
\end{proof}

This lemma, in turn, yields  immediately the following.

\begin{Lemma}\label{l:hutaxu5}
Suppose that $T$ is an ergodic Cartesian product of an $\infty$-step pro-nil system and a Bernoulli system, and that $S$ is ergodic of zero entropy with
$\Lambda_{\rm irr}(T)\cap\Lambda_{\rm irr}(S)=\emptyset.$
Then,
for all $\rho\in J(T,S)$, we have
$$ \int f\ot g\,d\rho=0$$
for all $f\in L^2\xbm$ and all $g\in L^2\ycn$ satisfying $g\perp L^2(\ck_{\rm rat}(S))$.
\end{Lemma}
\begin{proof}
It suffices to note that
$$
\int f\ot g\,d\rho=\int \EE(f|\ca_{{\bf NIL}_\infty}(T))\ot g\,d\rho
$$
as this pro-nil factor is the Pinsker factor of the Cartesian product,
and apply
 Lemma~\ref{l:hutaxu4}.
\end{proof}

In the following lemma we do not assume that the automorphisms $T$ and $S$ on $(X,\mu)$ and $(Y,\nu)$ respectively, are ergodic.

\begin{Lemma}\label{l:hutaxu6}
Suppose that $\Lambda_{\rm irr}(T)=\emptyset$
 and  a.e.\ ergodic component of $T$ is the Cartesian product of some $\infty$-step pro-nil system and a Bernoulli automorphism.
  Suppose that $S$ is of zero entropy and $\mathcal{K}_{\rm rel}(S)=\mathcal{K}(S)$. Then,
for each $\rho\in J(T,S)$, we have
$$\int f\ot g\,d\rho=0$$
for all $f\in L^2\xbm$ with continuous spectral measure and for all $g\in L^2\ycn$.
\end{Lemma}
\begin{proof}
Without loss  of generality, we can assume that $X$ and $Y$ are compact metric spaces
and
 $T$ and $S$ are homeomorphisms of $X$ and $Y$  respectively.
Then $\rho\in M(X\times Y,T\times S)$.
Let $\rho=\int_{M^e(X\times Y,T\times S)}\eta\,d\Bbb L(\eta)$
stand for the ergodic decomposition of $\rho$.
Since $\mu=(\pi_X)_\ast(\rho)$ and $\nu=(\pi_Y)_\ast(\rho)$, we obtain that
\begin{align*}
\mu&=\int_{M^e(X\times Y,T\times S)}(\pi_X)_\ast\eta\,d\Bbb L(\eta)
=\int_{M^e(X,T)}\kappa\,d(\pi_X)_{\ast\ast}(\Bbb L)(\kappa)\quad\text{ and}\\
\nu&=\int_{M^e(X\times Y,T\times S)}(\pi_Y)_\ast\eta\,d\Bbb L(\eta)
=\int_{M^e(Y,S)}\kappa\,d(\pi_Y)_{\ast\ast}(\Bbb L)(\kappa).
\end{align*}
Hence, the probabilities  $(\pi_X)_{\ast\ast}(\Bbb L)$ and $(\pi_Y)_{\ast\ast}(\Bbb L)$ represent
  the ergodic decomposition of $\mu$ and $\nu$, respectively.
Since $\mathcal{K}_{\rm rel}(S)=\mathcal{K}(S)$, it follows from Lemma~\ref{l:hutaxu1}
that there is a subset $\mathcal L_Y$
of full $(\pi_Y)_{\ast\ast}(\Bbb L)$-measure in $M^e(Y,S)$ such that the union
$\Lambda_0:=\bigcup_{\kappa\in \mathcal L_Y}\Lambda(S,\kappa)$ is countable.
Since $h(S)=0$, we can (and will) assume without loss of generality that
$h(S,\kappa)=0$ for  each $\kappa\in \mathcal L_Y$.

As $\Lambda_0$ is countable, the set
$\Lambda_0\setminus\mathbb Q$ is also countable. For
$\lambda\in\Lambda_0\setminus\mathbb Q$, let
$$
   E_\lambda
   :=
   \{\kappa\in M^e(X,T):\lambda\in\Lambda(T,\kappa)\}.
$$
By Lemma~\ref{lem:analytic}, $E_\lambda$ is Borel. Moreover,
$(\pi_X)_{**}(\mathbb{L})(E_\lambda)=0$
as otherwise $\la$ would be an eigenvalue of$T$
which contradicts
$\Lambda_{\rm irr}(T)=\emptyset$.
Let $\mathcal G_X\subset M^e(X,T)$ be a set of full
$(\pi_X)_{**}(\mathbb{L})$-measure such that, for every
$\kappa\in\mathcal G_X$, the system $(T,\kappa)$ is the Cartesian
product of an $\infty$-step pro-nil system and a Bernoulli
automorphism. Set
$$
   \mathcal L_X
   :=
   \mathcal G_X
   \setminus
   \bigcup_{\lambda\in\Lambda_0\setminus\mathbb Q}E_\lambda.
$$
Then $\mathcal L_X$ has full $(\pi_X)_{**}(\mathbb{L})$-measure and, for every
$\kappa\in\mathcal L_X$,
$$
   \Lambda_{\rm irr}(T,\kappa)
   \cap(\Lambda_0\setminus\mathbb Q)
   =
   \emptyset.
$$
Consequently, there exists a subset
$\mathcal L\subset M^e(X\times Y,T\times S)$ of full $\mathbb{L}$-measure
such that, for every $\eta\in\mathcal L$,
$$
   (\pi_X)_*\eta\in\mathcal L_X
   \quad\text{and}\quad
   (\pi_Y)_*\eta\in\mathcal L_Y.
$$
Hence
$h\bigl(S,(\pi_Y)_*\eta\bigr)=0
$
and, since
$\Lambda_{\rm irr}
   \bigl(S,(\pi_Y)_*\eta\bigr)
   \subset \Lambda_0\setminus\mathbb Q$,
we have
$$
   \Lambda_{\rm irr}
   \bigl(T,(\pi_X)_*\eta\bigr)
   \cap
   \Lambda_{\rm irr}
   \bigl(S,(\pi_Y)_*\eta\bigr)
   =
   \emptyset
$$
for every $\eta\in\mathcal L$.


Since $g-\EE(g|\mathcal K_{\text{rat}}(S))\perp L^2(\mathcal K_{\text{rat}}(S))$, in view of Lemma~\ref{l:hutaxu2},
  $$g-\EE(g|\mathcal K_{\text{rat}}(S))\perp L^2(\mathcal K_{\text{rat}}(S,(\pi_Y)_*(\eta)))$$
  for a subset of $\mathcal L$ of full $\mathbb{L}$-measure.
  Therefore, by Lemma~\ref{l:hutaxu5},
   $$
  \int_{X\times Y} f\otimes( g-\EE(g|\mathcal K_{\text{rat}}(S)))\,d\eta=0
  $$
  for $\mathbb L$-a.a.\ $\eta$. It follows that
   $$
  \int_{X\times Y} f\otimes( g-\EE(g|\mathcal K_{\text{rat}}(S)))\,d\rho=0.
  $$
To complete the proof,  it remains to note that
\begin{align*}
\int f\ot g\,d\rho&=\int f\ot \EE(g|\ck_{\rm rat}(S))\,d\rho+
\int f\ot(g- \EE(g|\ck_{\rm rat}(S)))\,d\rho\\
&=\int f\ot(g- \EE(g|\ck_{\rm rat}(S)))\,d\rho
\end{align*}
since the first integral vanishes (as the spectral measure of $f$ is continuous, while the spectral measure of $\EE(g|\ck_{\rm rat}(S))$ is discrete).
 \end{proof}

\subsubsection{Proof of Theorem~\ref{t:hutaxu1}}
Recall now that Frantzikinakis and Host proved in \cite{Fr-Ho} that each logarithmic Furstenberg system $(X_{\mob},\kappa,T)$ ($T$ stands for the shift), $\kappa\in V^{\rm log}(\mob)$ is a factor of a system which has no irrational spectrum and a.e. ergodic component is of the form an
$\infty$-step pro-nil system times a Bernoulli automorphism. Moreover, Tao in \cite{Ta00} proved that the spectral measure of $\pi_0$ is Lebesgue for each logarithmic Furstenberg system of the M\"obius function. We now apply Lemma~\ref{l:hutaxu6} (with $f=\pi_0$) to obtain the short interval extension of the main result in \cite{Hu-Ta-Xu}:

\begin{proof}[Proof of Theorem~\ref{t:hutaxu1}]
 According to \cite{Ab-Le-Ru}, \cite{Ab-Ku-Le-Ru} and  \cite[Lemma~1.8]{Ka-Le-Ri-Te}, we need to prove the logarithmic strong $\mob$-MOMO property of $(Y,S)$, that is, we need to prove that if $(b_k)$ is an increasing sequence of natural numbers satisfying
\beq\label{momo67}
b_{k+1}-b_k\to\infty\footnote{
Although the logarithmic strong MOMO property is usually formulated for sequences $(b_k)$ such that $\delta(\{b_k\colon k\geq1\})=0$, it is equivalent to require it only for sequences satisfying $b_{k+1}-b_k\to\infty$; this follows from the proof of Lemma 1.8 in \cite{Ka-Le-Ri-Te}.}\eeq
and $(y_k)\subset Y$, then
\beq\label{momo68}
\lim_{K\to\infty} \frac1{\log b_K}\sum_{k<K}\Big|\sum_{b_k\leq n<b_{k+1}}\frac{\mob(n)}nf(S^ny_k)\Big|=0.\eeq
We now repeat the main arguments from \cite{Ka-Ku-Le-Ru}. Let $\mathbb{A}_3:=\{e^{2\pi ij/3}\colon j=0,1,2\}$, and set
$$
\underline{x}=(x_n),\;x_n=(S^{n-b_k}y_k,e_k)\text{ for }b_k\leq n<b_{k+1}\text{ and }x_n=x_0\text{ for }n<0,$$
where $x_0=(y_0,e_0)\in Y\times\mathbb{A}_3$ is arbitrary. Let $T$ stand for the shift on $X:=(Y\times\mathbb{A}_3)^{\Z}$. The $e_k$s are selected so that
$$
e_k\sum_{b_k\leq n<b_{k+1}}\frac{\mob(n)}nf(S^{n-b_k}y_k)\in\{0\}\cup\{z\in\C^\ast\colon {\rm arg}(z)\in [-\pi/3,\pi/3]\}.$$
So, we need to show that
$$
\frac1{\log b_K}\sum_{k<K}\sum_{b_k\leq n<b_{k+1}}e_kf(S^{n-b_k}y_k)\frac{\mob(n)}n\to 0\text{ when }K\to\infty.$$
By setting $F=f\ot id$ (i.e. $F(v,a)=a_0f(v_0)$), we need to prove
\beq\label{momo69}\frac1{\log b_K}\sum_{n<b_K} F(T^n\underline{x})\frac{\mob(n)}n=
\frac1{\log b_K}\sum_{k<K} \sum_{b_k\leq n<b_{k+1}}F(T^n\underline{x})\frac{\mob(n)}n\to 0.\eeq
Set $X_{\underline x}:=\ov{\{T^n\underline x\colon n\in\Z\}}$.
We intend to apply Lemma \ref{l:hutaxu6}, together with the Furstenberg-system representation recalled above, to establish logarithmic M\"obius orthogonality of $(X_{\underline x},T)$, so take $\nu$ a logarithmically visible measure in $(X_{\underline x},T)$. Assume first that $\underline x$ is logarithmically generic for $\nu$, that is, for some $(N_k)$, we have
\beq\label{momo70}
\frac1{\log N_s}\sum_{n<N_s}\frac1n\delta_{T^n\underline x}\to \nu.\eeq
Set $C:=\{v\in X_{\underline x}\colon (v_1,a_1)=(Sv_0,a_0)\}$. In view of \eqref{momo67},
$$
\Big(\frac1{\log N_s}\sum_{n<N_s}\frac1n\delta_{T^n\underline x}\Big)(C)=\frac1{\log N_s}\sum_{n<N_s; x_{n+1}=(S\times id)x_n}\frac1n \to 1$$
when $s\to\infty$. Since $C$ is closed, $\nu(C)=1$ and also $\nu(\bigcap_{n\in\Z}T^{-n}C)=1$, that is,
\beq\label{momo71}
\nu(\{(v_j,a_j))_{j\in\Z}\in X\colon (v_j,a_j)=(S^jv_0,a_0)\text{ for all }j\in\Z\})=1.\eeq
Let $\nu^{(0)}$ be the projection of $\nu$ on the $0$-coordinate. Then, using~\eqref{momo71},
$$
pr_0\circ T=(S\times Id)\circ pr_0\;\;\nu-\text{a.e.}$$
Since $Y\times\mathbb{A}_3$ consists of three $S\times id$-invariant sets $Y\times\{e^{2\pi ij/3}\}$, the measure $\nu^{(0)}$ is a (up to some obvious identification) convex combination of three $S$-invariant measures. Moreover, via \eqref{momo71}, the map
$$
(v_0,a_0)\mapsto ((S\times id)^j(v_0,a_0))_{j\in\Z}$$
settles a measure-theoretic isomorphism $(S\times Id,\nu^{(0)})$ and $(T,\nu)$, so the relative Kronecker factor of $(T,\nu)$ is the same as its Kronecker factor, and we can apply~Lemma \ref{l:hutaxu6}.
To complete the proof we should consider an arbitrary point $\underline{x}'$ being logarithmically generic for $\nu$. In this situation the topological structure of $X_{\underline{x}}$ is decisive. For example, if $\underline{x}'=\lim_{r\to \infty} T^{n_r}\underline x$ with $n_r\to\infty$  then by writing $\underline{x}'=(v_j,a_j)_{j\in\Z}$ there can be at most one $j$ such that $T(v_j,a_j)\neq (v_{j+1},a_{j+1})$, see for example \cite{Ab-Ku-Le-Ru}.
\end{proof}

\begin{Cor}\label{c:stmomo}
Let  $(Y,S)$ be a zero entropy topological system whose all ergodic measures yield weakly mixing automorphisms.
Then $(Y,S)$ satisfies the logarithmic strong $\mob$-MOMO property (in particular, $(Y,S)\perp_{\rm log} \mob$).
\end{Cor}

\begin{Remark}\label{r:apropos} Note that if $(Y,S)$ does not satisfy the assumptions in Theorem~\ref{t:hutaxu1}, then for some $\nu\in M(X,T)$, we have $\ck(S,\nu)\subsetneq \ca_{{\rm {\bf DISP}}
_{\rm ec}}(S,\nu)$. By taking the latter factor, we obtain a system which is represented by an invariant measure in a universal model for the class DISP$_{\rm ec}$ and for which the logarithmic strong $\mob$-MOMO property remains unproven (and which is the main obstacle to prove the logarithmic Sarnak's conjecture for the class DISP$_{\rm ec}$).\end{Remark}



\section{Appendix ``Separable subsets for $d$-bar metric'' (proof of Theorem~\ref{t:TAustin})}
\begin{center} by T. Austin
\end{center}

In this note, the term `automorphism' refers to an invertible measure-preserving transformation on a standard Borel probability space, or to the resulting measure-preserving system as a whole.

Let $(K,d)$ be a nonempty compact metric space and let $S$ be the leftward shift on $K^\bbZ$.  Let $P$ be the space of $S$-invariant Borel probability measures on $K^\bbZ$, and by default give it the vague topology, which is compact and metrizable.  The subset $P_{\rm{e}}$ of ergodic elements of $P$ is G$_\delta$ in this topology, and hence Borel.

The space $P$ admits this generalization of Ornstein's ``d-bar'' metric:
\[\ol{d}(\nu,\nu') := \inf\Big\{\int d(y_0,y'_0)\ \la(\d y,\d y'):\ \la\ \hbox{a joining of}\ \nu\ \hbox{and}\ \nu'\Big\} \qquad (\nu,\nu' \in P).\]
By vague compactness, this infimum is always attained.  Furthermore, by taking suitable ergodic components, it is always attained by an ergodic joining if $\mu$ and $\nu$ are themselves ergodic.  If $K$ has at least two points, then $\ol{d}$ generates a topology on $P$ which is strictly stronger than the vague topology, and which is neither compact nor separable.  Other recent works using this metric include \cite{Ba-Ca-Kw-Op,Ba-La}.

Intuitively, the relationship between $\ol{d}$ and the vague topology on $P$ is similar to the relationship between the $\ell^\infty$-metric and the product topology on $[0,1]^\bbN$.

Although $\ol{d}$ is strictly stronger than the weak topology, we do have the following comparison.

\begin{Lemma}\label{lem:Borel}
If $E$ is a $\ol{d}$-closed and $\ol{d}$-separable subset of $P$, then it is K$_{\sigma\delta}$ and hence Borel for the vague topology.
\end{Lemma}

\begin{proof}
For any $\nu \in P$ and $\delta > 0$, let $C(\nu,\delta)$ be the set of all shift-invariant probability measures $\la$ on $K^\bbZ \times K^\bbZ$ which satisfy
\[\int d(y_0,y'_0)\ \la(\d y,\d y') \le \delta \qquad \hbox{and} \qquad (\hbox{first coord. proj. of $\la$}) = \nu.\]
This is compact for the vague topology.  If $\psi\colon K^\bbZ \times K^\bbZ \to K^\bbZ$ is the second coordinate projection, then pushing forward by $\psi$ acts continuously on probability measures for the vague topology, and therefore the set
\[\{\psi_\ast\la:\ \la \in C(\nu,\delta)\}\]
is also compact in the vague topology.  This set is precisely the $\ol{d}$-closed ball $\ol{B}_{\ol{d}}(\nu,\delta)$.

Since $E$ is $\ol{d}$-separable, it has a countable $\ol{d}$-dense subset $J$.  Then, since $E$ is also $\ol{d}$-closed, we have
\[E = \bigcap_{k=1}^\infty \bigcup_{\nu \in J}\ol{B}_{\ol{d}}(\nu,1/k).\]
So this is K$_{\sigma\delta}$ for the vague topology.
\end{proof}

Separable subsets of $(P,\ol{d})$ arise naturally in the following way.

\begin{Lemma}\label{lem:sep}
Fix an automorphism $\boldsymbol{X} = (X,\mu,T)$, and let
\[E := \{\nu \in P:\ (K^\bbZ,\nu,S)\ \hbox{is a factor of}\ \boldsymbol{X}\}.\]
Then $E$ is $\ol{d}$-separable.
\end{Lemma}

\begin{proof}
Let $F$ be the set of all measurable maps from $X$ to $K$ modulo agreement $\mu$-a.e., and give $F$ the topology of convergence in probability.  This topology is generated by the metric
\[d_F(\pi,\pi') := \int d(\pi(x),\pi'(x))\ \mu(\d x)  \qquad (\pi,\pi' \in F).\]
Since $X$ is standard and $K$ is compact, the metric $d_F$ is complete and separable.

For each $\pi \in F$, let $\pi^\bbZ:= (\dots,\pi\circ T^{-1},\pi,\pi\circ T,\dots)$, regarded as an equivariant Borel map from $(X,T)$  to $(K^\bbZ,S)$.  Then $E$ is the image of $F$ under the mapping $\pi \mapsto \pi^\bbZ_\ast \mu$.  This mapping is a contraction from $d_F$ to $\ol{d}$.  Indeed, if $\pi,\pi' \in F$, then the joint distribution of $\pi^\bbZ$ and $(\pi')^\bbZ$ is a joining $\la$ of $\pi_\ast^\bbZ \mu$ and $(\pi')^\bbZ_\ast \mu$ which satisfies
\[\int d(y_0,y'_0)\ \la(\d y,\d y') = \int d(\pi(x),\pi'(x))\ \mu(\d x) .\]
So $E$ is a continuous image of a separable space, hence also separable.
\end{proof}

The implication from the previous lemma can be reversed in a way that respects ergodicity.

\begin{Prop}\label{prop:sep}
If $E\subset P_{\rm{e}}$ and $E$ is $\ol{d}$-separable, then there is an ergodic automorphism $\boldsymbol{X} = (X,\mu,T)$ such that $(K^\bbZ,\nu,S)$ is a factor of $\boldsymbol{X}$ for every $\nu \in E$.
\end{Prop}

\begin{proof}
\emph{Step 1.}\quad Let $\bbN^\ast = \{\emptyset\}\cup \bbN \cup \bbN^2\cup \cdots$ be the countable set of finite-length strings of positive integers.  We regard it as the vertex set of a tree in which the children of $\a = (\a_1,\dots,\a_n)$ are all possible extensions $(\a_1,\dots,\a_n,\b)$ for $\b \in \bbN$.  We sometimes abbreviate this child to $\a\b$. We include the empty string $\emptyset$ as an element of $\bbN^\ast$, so its children are the elements of $\bbN$.

In addition, pick an enumeration $\bbN^\ast = \{\a^{(1)},\a^{(2)},\dots\}$ in which parents always appear before their children.  In particular, it must be the case that $\a^{(1)} = \emptyset$.  For example, such an enumeration can be obtained by defining the `weight' of a string in $\bbN^\ast$ to be the sum of its entries; then writing $\emptyset$, followed by a list of all strings of weight $1$, followed by all strings of weight $2$, and so on.

We may clearly assume that $E$ is nonempty.  Then, since it is $\ol{d}$-separable, we can choose a mapping
\[\bbN^\ast \to E:\a \mapsto \nu_\a\]
with the following two properties:
\begin{enumerate}
\item[i)] (Cauchy estimate) If $\a  \in \bbN^n$ with $n\ge 1$ and $\b \in \bbN$, then
\[\ol{d}(\nu_\a,\nu_{\a\b}) < 2^{-n}.\]
Let $\la_{\a\b}$ be an ergodic joining of $\nu_\a$ and $\nu_{\a\b}$ which witnesses this inequality.
\item[ii)] (Density) For any $\nu \in E$, there exists $(\a_1,\a_2,\dots) \in \bbN^\bbN$ such that
\[\ol{d}(\nu_{(\a_1,\dots,\a_n)},\nu) \to 0 \qquad \hbox{as}\ n\to\infty.\]
\end{enumerate}
Here is one way to construct such a mapping.  Let $J$ be a countable $\ol{d}$-dense subset of $E$, and now choose the measures $\nu_\a$ recursively as follows.  First pick $\nu_\emptyset$ arbitrarily.  Next, let $\nu_1$, $\nu_2$, \dots be a sequence that includes every member of $J$, with repetitions if necessary.  Beyond that, once we have already chosen $\nu_\a$ for some $\a \in \bbN^n$ with $n\ge 1$, let $\nu_{\a 1}$, $\nu_{\a 2}$, \dots be a sequence that includes every member of $J\cap B_{\ol{d}}(\nu_\a,2^{-n})$, with repetitions if necessary.  Once this recursion is complete, the mapping obtained has property (i) by construction, and it also has property (ii) because every $\nu \in E$ is the limit of a sequence in $J$ that converges  as fast as we wish according to $\ol{d}$.

\vspace{7pt}

\emph{Step 2.}\quad Now let $(X_\a,\mu_\a,T_\a)$ be a copy of $(K^\bbZ,\nu_\a,S)$ for every $\a \in \bbN^\ast$.  Let
\[X := \prod_{\a \in \bbN^\ast} X_\a \qquad \hbox{and} \qquad  T := \bigtimes_{\a \in \bbN^\ast} T_\a.\]
Since $\bbN^\ast$ is countable, $X$ is still standard.

We construct $\mu$ on $X$ as a certain joining of all the measures $\mu_\a$.  We first construct recursively a joining $\mu^{(n)}$ of the finite collection $\mu_{\a^{(1)}}$, \dots, $\mu_{\a^{(n)}}$ for each $n$:
\begin{itemize}
\item To begin, let $\mu^{(1)} := \mu_\emptyset$.
\item To continue, suppose that $\mu^{(n)}$ has already been constructed, and consider $\a^{(n+1)}$.  Its parent in $\bbN^\ast$ equals $\a^{(i)}$ for some $i \in \{1,2,\dots,n\}$, and we can write $\a^{(n+1)} = \a^{(i)}\b$ for some $\b \in \bbN$.

We already have a joining $\mu^{(n)}$ of $X_{\a^{(1)}}$, \dots, $X_{\a^{(n)}}$, and property (i) above gives an ergodic joining $\la_{\a^{(i)}\b}$ of $X_{\a^{(i)}}$ and $X_{\a^{(n+1)}}$.   Form the relative product of these two joinings over the common coordinate factor $X_{\a^{(i)}}$, and let $\mu^{(n+1)}$ be a typical ergodic component of it.  This continues the recursion.
\end{itemize}

By construction, this sequence of measures on the spaces $X_{\a^{(1)}} \times \cdots \times X_{\a^{(n)}}$ is consistent under coordinate projection.  Therefore these measures are all the images of a unique measure $\mu$ on the infinite product space $X$ by the Kolmogorov extension theorem. Since $\mu$ is an inverse limit of ergodic invariant measures, it is still invariant and ergodic.

\vspace{7pt}

\emph{Step 3.}\quad To finish, consider any $\nu \in E$, and pick an infinite sequence $(\a_1,\a_2,\dots) \in \bbN^\bbN$ as in property (ii) from Step 1.

For each $i$, there is a coordinate projection
\[\pi^{(i)}\colon X\to X_{(\a_1,\dots,\a_i)}.\]
By our construction in Step 2, the joint distribution of $\pi^{(i)}$ and $\pi^{(i+1)}$ under $\mu$ is equal to the ergodic joining $\la_{(\a_1,\dots,\a_{i+1})}$ given by property (i) from Step 1.  Therefore
\[\int d(\pi^{(i)}_0(x),\pi^{(i+1)}_0(x))\ \mu(\d x) = \int d(y_0,y_0')\ \la_{(\a_1,\dots,\a_{i+1})}(\d y,\d y') < 2^{-i}.\]
By Markov's inequality, it follows that the sequence $(\pi_0^{(i)}(x))_{i\ge 1}$ is Cauchy for $\mu$-a.e. $x$, and so the maps $\pi^{(i)}$ converge $\mu$-a.e. to a limit map $\pi\colon X \to K^\bbZ$.  The distribution of this limit map is
\[\lim_{i\to\infty} \pi^{(i)}_\ast \mu = \lim_{i\to\infty} \nu_{(\a_1,\dots,\a_i)} = \nu,\]
using again property (ii) from Step 1.  So $\pi$ is a factor map from $(X,\mu,T)$ to $(K^\bbZ,\nu,S)$.
\end{proof}

We now use Proposition~\ref{prop:sep} to characterize the following property.

\begin{Def}
Let $\boldsymbol{X}$ and $\boldsymbol{Y}$ be automorphisms and assume that
$\boldsymbol{X}$ is ergodic.  We say $\boldsymbol Y$ is \textbf{enclosed} by $\boldsymbol X$ if $\boldsymbol Y$ is a factor of ${\boldsymbol W}\times \boldsymbol X$ for some trivial automorphism $\boldsymbol W$.  An automorphism is \textbf{enclosed} if it is enclosed by some ergodic automorphism.
\end{Def}

In this definition, we can always take the space of $\boldsymbol W$ to be $[0,1]$ with Lebesgue measure, but we do not need this restriction.

Let $(K^\bbZ,\nu,S)$ be a shift system for a compact metric space $K$ as before.  Up to isomorphism, any automorphism can be put into this form.  One version of the ergodic decomposition theorem asserts that there is a unique probability measure $\theta_\nu$ on $P_{\rm{e}}$ such that
\[\nu = \int_{P_{\rm{e}}}\omega \ \theta_\nu(\d \omega).\]

\begin{Cor}\label{cor:Tim}
The shift system $(K^\bbZ,\nu,S)$ is enclosed if and only if there is a $\ol{d}$-separable and $\ol{d}$-closed subset $E$ of $P_{\rm{e}}$ such that $\theta_\nu E = 1$.
\end{Cor}

\begin{proof}
\emph{($\Rightarrow$).}\quad Let $(X,\mu,T)$ be an ergodic automorphism and $\pi$ be a factor map from $\boldsymbol{W}\times \boldsymbol{X}$ to $(K^\bbZ,\nu,S)$.  Let $\boldsymbol{W} := (W,\kappa,\mathrm{id})$ After modifying $\pi$ on a negligible set if necessary, we may assume that
\[\pi(w,Tx) = S\pi(w,x) \qquad \hbox{for strictly all}\ (w,x) \in W\times X.\]
It follows that
\[\nu = \pi_\ast (\kappa\times \mu) = \int_W \pi(w,\cdot)_\ast \mu\ \kappa(\d w).\]
Also, $\pi(w,\cdot)_\ast \mu$ is an element of $P_{\rm{e}}$ for each $w$, because it is a factor of the ergodic system $\boldsymbol{X}$.  In the formula above, the right-hand side is an integral of a measurable family of ergodic invariant measures, so by uniqueness it must agree with the ergodic decomposition of $\nu$.  Therefore the measure $\theta_\nu$ is supported on the closure of the separable set $E$ from Lemma~\ref{lem:sep}, which is Borel for the vague topology by Lemma~\ref{lem:Borel}.

\vspace{7pt}

\emph{($\Leftarrow$).}\quad Let $E \subset P_{\rm{e}}$ be $\ol{d}$-separable, $\ol{d}$-closed, and satisfy $\theta_\nu E = 1$.  By Proposition~\ref{prop:sep}, there is an ergodic automorphism $(X,\mu,T)$ such that $(K^\bbZ,\omega,S)$ is a factor of $(X,\mu,T)$ for every $\omega \in E$.  As in the proof of Lemma~\ref{lem:sep}, let $F$ be the space of all measurable maps from $X$ to $K$ modulo agreement $\mu$-a.e., and give $F$ the topology of convergence in probability.  This topology is complete and separable.  Now consider the set
\[\t{E} := \{(\omega,\pi) \in E\times F:\ \pi^\bbZ_\ast \mu = \omega\}.\]
This is a Borel subset of the standard measurable space $E\times F$, and by our choice of $(X,\mu,T)$ the projection map from $\t{E}$ to $E$ is surjective.  Therefore the measurable selector theorem provides a Borel subset $W$ of $E$ with $\theta_\nu W = 1$ and a Borel map $W \to F\colon \omega \mapsto \pi_\omega$ such that $(\pi_\omega)^\bbZ_\ast\mu = \omega$ for every $\omega \in W$.  Now standard constructions give a single Borel map $\pi\colon W\times X\to K$ such that $\pi_\omega$ agrees a.e. with $\pi(\omega,\cdot)$ for every $\omega$ (see, for instance, the proof of~\cite[Theorem 1]{Mac}).  

Let $\kappa$ be given by restricting $\theta_\nu$ to $W$.  To finish, observe that $\pi^\bbZ\colon W\times X\to K^\bbZ$ is Borel, intertwines $\mathrm{id}\times T$ with $S$, and satisfies
\[\pi^\bbZ_\ast (\kappa \times \mu) = \int_W \pi^\bbZ(\omega,\cdot)_\ast\mu\ \kappa(\d \omega) = \int_W (\pi_\omega)^\bbZ_\ast \mu\ \theta_\nu(\d \omega) = \int_W \omega\ \theta_\nu(\d\omega) = \nu.\]
So $(K^\bbZ,\nu,S)$ is a factor of $(W,\kappa,\mathrm{id})\times \boldsymbol{X}$.
\end{proof}

\

{\sl AI declaration.} This article draws on a part of our earlier preprint \cite{Aa-Da-Ku-Le}, which we prepared without AI assistance. We used ChatGPT and Claude to help edit and organize the present manuscript as well as to check mathematical arguments.
We note that Theorem~\ref{t:AIkol} was suggested and its proof was generated by ChatGPT. Appendix~5 has not been altered since the earlier preprint \cite{Aa-Da-Ku-Le}.
We take full responsibility for the article’s content.

\

{\sl Acknowledgments.}  The research of the second, third, and fourth authors was supported in part by Narodowe Centrum Nauki (NCN) under grant UMO-2026/61/B/ST1/00295.


%
%
%
%
%

\vspace{5ex}

\noindent
School of Math. Sciences,\\
 Tel Aviv University,\\
  69978 Tel Aviv, Israel

\vspace{5ex}

\noindent
Faculty of Mathematics and Computer Science\\
Nicolaus Copernicus University, \\
Chopin street 12/18, 87-100 Toru\'n, Poland

\vspace{1ex}
and

\vspace{1ex}\noindent
B. Verkin Institute for Low Temperature Physics and Engineering\\
of the National Academy of Sciences of Ukraine\\
47 Nauky Ave., Kharkiv, 61103, Ukraine \\

\noindent
Faculty of Mathematics and Computer Science\\
Nicolaus Copernicus University, \\
Chopin street 12/18, 87-100 Toru\'n, Poland\\

\noindent
aaro@tau.ac.il,\\alexandre.danilenko@gmail.com,\\joasiak@mat.umk.pl, \\mlem@mat.umk.pl,
\end{document}